\documentclass[11pt]{article}
\usepackage[T1]{fontenc}
\usepackage[utf8]{inputenc}
\usepackage[english]{babel}
\usepackage{amsmath,amssymb,amsthm,mathtools}
\usepackage{geometry}
\usepackage{tikz}
\usepackage{hyperref}
\usepackage{enumitem}
\usepackage{xcolor}

\definecolor{coneBlue}{HTML}{5B9BD5}
\definecolor{coneOrange}{HTML}{ED7D31}
\definecolor{coneGreen}{HTML}{70AD47}
\definecolor{sepBlue}{HTML}{264478}
\definecolor{sepRed}{HTML}{A61C1C}

\usetikzlibrary{arrows.meta,patterns,calc}

\hypersetup{
  colorlinks=true,
  linkcolor=blue!55!black,
  citecolor=blue!55!black,
  urlcolor=blue!55!black
}

\numberwithin{equation}{section}

\theoremstyle{plain}
\newtheorem{theorem}{Theorem}[section]
\newtheorem{lemma}[theorem]{Lemma}
\newtheorem{proposition}[theorem]{Proposition}
\newtheorem{corollary}[theorem]{Corollary}

\theoremstyle{definition}
\newtheorem{definition}[theorem]{Definition}

\theoremstyle{remark}
\newtheorem{remark}[theorem]{Remark}
\newtheorem{statement}[theorem]{Statement}

\DeclareMathOperator{\pos}{pos}
\DeclareMathOperator{\conv}{conv}
\DeclareMathOperator{\des}{des}

\DeclareMathOperator{\Span}{span}
\DeclareMathOperator{\Stab}{Stab}
\DeclareMathOperator{\Ker}{Ker}

\newcommand{\R}{\mathbb R}
\newcommand{\E}{\mathbb E}
\newcommand{\Pp}{\mathbb P}

\newcommand{\cA}{\mathcal A}
\newcommand{\cB}{\mathcal B}

\newcommand{\cZ}{\mathcal Z}

\title{Radon Partitions, Conic Partitions, and the Multidimensional Arcsine Law}
\date{}
\author{Kseniia Barysheva}

\begin{document}

\maketitle

\begin{abstract}
We study Radon partitions of points of random walks and their linear analog:
partitions of a vector configuration into two parts whose positive hulls
intersect.
For random walks with exchangeable increments in the general affine position,
we derive an explicit generating function for the expected numbers of
Radon partitions with prescribed part sizes.
For symmetrically exchangeable random walks, exchangeable random bridges,
and their joint systems in general linear position, we similarly obtain
the full generating polynomial for the expected numbers of conic Radon
partitions and prove that it depends only on the dimension and the
component lengths, but not on the distribution of the increments.
The extreme coefficients of the generating function for conic Radon
partitions yield the Kabluchko--Vysotsky--Zaporozhets formula for the
probability that the convex hull of an arbitrary system of random walks
and bridges absorbs the origin.
In dimension $d=1$, our formulas recover the discrete Sparre Andersen
arcsine law, while in arbitrary dimension they yield its multidimensional
generalization.
In critical cases, the resulting formulas reduce to the known
Eulerian distributions of the sizes of affine and linear Radon
partitions.
\end{abstract}

\section{Introduction}

The classical theorem of Radon states that any $d+2$ points in
$\mathbb R^d$ admit a partition into two parts whose convex hulls
intersect \cite{Radon1921}.
If the points are in general affine position, such a partition is called
the Radon partition, and it is unique up to interchanging its parts.
If the points are chosen at random, the problem of determining the sizes
of the parts of the Radon partition generalizes the classical Sylvester
problem concerning the probability that random points are in convex
position.
Indeed, $d+2$ points in general affine position fail to be in convex
position if and only if one of the parts of their Radon partition
consists of a single point.

Random Radon partitions were studied by the author \cite{Barysheva} and
by Kabluchko and Panzo \cite{KabluchkoPanzo}.
They independently proved that the distribution of the size of a part
for a random walk with $d+2$ steps and exchangeable increments is
universal, that is, it does not depend on the distribution of the
increments.
It is natural to generalize the problem of Radon partitions to the case
of $n>d+2$ points, which we solve in this paper.

For $n>d+2$, the Radon partition need no longer be unique, and therefore
the natural object is the number of partitions with a prescribed part
size:

$$
R_k(S)
:=
\#\Bigl\{
I\subset [n]:
|I|=k,\ 
\operatorname{conv}\{S_i:i\in I\}
\cap
\operatorname{conv}\{S_j:j\notin I\}
\neq\varnothing
\Bigr\}.
$$

In the present paper, we show that for the points of a random walk with
exchangeable increments, the expectation $\mathbb E R_k(S)$ is
universal.
Thus, the result of Barysheva and Kabluchko--Panzo for the critical case
$n=d+2$ extends to an arbitrary number of points.

At the same time, we consider the linear, or conic, version of this
problem.
For vectors $S_1,\ldots,S_n\in\mathbb R^d$, we call a partition
$
[n]=I\sqcup I^c
$
a \emph{conic Radon partition} if

$$
\operatorname{pos}\{S_i:i\in I\}
\cap
\operatorname{pos}\{S_j:j\in I^c\}
\neq\{0\},
$$
where $\operatorname{pos}$ denotes the positive hull.
We denote the number of conic partitions by $Z_q(S)$.

In the critical case $n=d+1$, such a partition is unique up to
interchanging its parts.
The distribution of the size of its smaller part was obtained in an
equivalent form by Kabluchko and Panzo
\cite[Theorem~4.5]{KabluchkoPanzo}.

For $n>d+1$, there may be many conic partitions. In this paper, we show that the expectation $\mathbb E Z_q(S)$ is also
universal for random walks, random bridges, and their combinations,
provided that the increments are exchangeable in the bridge case and
symmetrically exchangeable in the walk case.
Moreover, we explicitly determine the generating function of
$\mathbb E Z_q(S)$.

Another source of motivation for the conic problem is the classical
arcsine law for random walks.
Let
$
S_i=X_1+\cdots+X_i,\ 1\le i\le n,
$
be a one-dimensional random walk, and let

$$
N_n^+:=\#\{i\in\{1,\ldots,n\}:S_i>0\}
$$
denote the number of its positive partial sums.
Under the assumptions that the increments are symmetrically exchangeable and
non-degenerate, the Sparre Andersen theorem
\cite{SparreAndersenI,SparreAndersenII} states that the distribution of
$N_n^+$ does not depend on the distribution of the increments and is
given by

$$
\mathbb P(N_n^+=k)
=
\frac{1}{4^n}
\binom{2k}{k}
\binom{2n-2k}{n-k},
\qquad 0\le k\le n.
$$

This distribution is commonly called the discrete arcsine law.

In dimension $d>1$, there is no longer a canonical notion of positivity
for a vector.
Its natural replacement is its position relative to a linear
hyperplane.

For a configuration $S_1,\ldots,S_n\in\mathbb R^d$ and a subset
$I\subset\{1,\ldots,n\}$, the condition

$$
\operatorname{pos}\{S_i:i\in I\}
\cap
\operatorname{pos}\{S_j:j\notin I\}
=
\{0\}
$$
is, under general linear position, equivalent to the fact that the two
corresponding groups of vectors can be strictly separated by a
hyperplane passing through the origin: the vectors indexed by $I$ lie
in one open half-space, while the remaining vectors lie in the opposite
one.

Consequently, the distribution of conic partitions according to their
part sizes can be viewed as a multidimensional analogue of the
distribution of the number of positive partial sums.
For $d=1$, the corresponding numbers of strictly separable subsets are
completely determined by $N_n^+$, and our formulas recover the classical
Sparre Andersen law.

Another multidimensional analogue of the arcsine law was proposed by
Kabluchko, Vysotsky and Zaporozhets \cite{KVZ2019arcsine}.
They computed the expected number of $k$-element subsets
$J\subset\{1,\ldots,n\}$ for which

$$
0\notin\operatorname{conv}\{S_j:j\in J\}.
$$

This statistic differs from the distribution of conic partitions
according to their part sizes considered here, although both problems
are based on the geometry of linear dependencies and positive hulls of
random-walk points.

As a consequence of the theorem on conic partitions, we obtain the
theorem on the absorption of the origin by the convex hull of a random
walk.
Kabluchko, Vysotsky and Zaporozhets proved that for a random walk
$S_1,\ldots,S_n$ in $\mathbb R^d$ with symmetrically exchangeable
increments satisfying the general-position condition,

$$
\mathbb P\bigl(
0\in\operatorname{conv}(S_1,\ldots,S_n)
\bigr)
=
\frac{2}{2^n n!}
\sum_{r\geq 0}B(n,d+1+2r),
$$
where $B(n,j)$ are the type-$B$ analogues of the unsigned Stirling
numbers of the first kind.

This formula, as well as its analogues for random bridges, was obtained
in \cite{KVZ2017weyl}; the joint generalization to configurations
consisting of several random walks and bridges is contained in
\cite{KVZ2017faces}.
Our results can be regarded as a generalization of these formulas, which
appear in our results as the extreme case

$$
Z_0=Z_n
=
\mathbf 1_{\{0\in\operatorname{int}
\operatorname{conv}(S_1,\ldots,S_n)\}}.
$$

The proof scheme of our theorem also essentially follows the method of
Kabluchko, Vysotsky and Zaporozhets in
\cite{KVZ2017weyl,KVZ2017faces}: the geometric problem is reduced to
the question of whether a linear subspace intersects Weyl chambers and
their faces, after which the number of intersected faces is computed
using Zaslavsky's theorem.

The paper is organized as follows.
In Section~2, we discuss the problem setting in more detail.
In Sections~3--6, we reduce the problem to an equivalent problem
concerning intersections with faces of a hyperplane arrangement and
prove the universality of the expectations $\mathbb E Z_q$.
In Section~7, we obtain a closed formula for the generating function of
these expectations.
In Section~8, the Radon partition problem is solved by an analogous
method.
In Section~9, we discuss connections with the work of Kabluchko,
Vysotsky and Zaporozhets on absorption problems and the multidimensional
analogue of the arcsine law.

\section{Main Definitions and Results}

\paragraph{Conic partitions, linear partitions, and Radon partitions.}

For $n\in\mathbb N$, put $[n]:=\{1,\dots,n\}$. Let
$T=(t_1,\dots,t_n)$ be a configuration of vectors in $\mathbb R^d$, which
we also regard as a linear map

$$
T:\mathbb R^n\to\mathbb R^d,\qquad
Tg=\sum_{i=1}^n g_i t_i.
$$
Put
$T_I=(t_i)_{i\in I}$ and define the positive hull by

$$
\pos(T_I)
=
\left\{\sum_{i\in I}\lambda_i t_i:\lambda_i\ge0\right\}.
$$
By convention, $\pos(\varnothing)=\{0\}$ and
$\conv(\varnothing)=\varnothing$.

\begin{definition}
Let $T=(t_1,\dots,t_n)\subset\R^d$.
A partition $[n]=I\sqcup I^c$
is called a \emph{conic Radon partition} if

$$
\pos(T_I)\cap\pos(T_{I^c})\neq\{0\}.
$$
\end{definition}

\begin{definition}
For
$1\le q\le n-1$, let

$$
Z_q(T)
:=
\#\left\{
I\subseteq[n]:
|I|=q,\quad
\pos(T_I)\cap\pos(T_{I^c})\neq\{0\}
\right\}
$$
denote the number of conic Radon partitions whose first part has
cardinality $q$.
In this definition, the partition is ordered: the subsets
$I$ and $I^c$ are counted separately. In particular, if $2q=n$, then
every unordered partition is counted twice in $Z_q(T)$.
\end{definition}

We now give several considerations explaining why such partitions are
natural to consider.

\begin{definition}
Let $T=(t_1,\dots,t_n)\subset\R^d$.
A partition $[n]=I\sqcup I^c$
is called a \emph{Radon partition} if

$$
\conv(T_I)\cap\conv(T_{I^c})\neq\varnothing.
$$
\end{definition}

Let us recall Radon's theorem (see~\cite{Radon1921}; for a modern
exposition, see~\cite[Section~5.6]{Matousek}).

\begin{theorem}[Radon]
For points $t_1,\dots,t_{d+2}\in\R^d$, there exists at least one Radon
partition.
If the points are in general affine position, then this partition is
unique up to interchanging its parts.
\end{theorem}

Since the convex hull differs from the positive hull only by the
condition that the sum of the coefficients equals $1$, conic partitions
generalize Radon partitions.
In particular, if the convex hulls have a common nonzero point, then the
partition is conic.

For an arbitrary number of points, define the number of Radon partitions
with a fixed size of one part by
\begin{equation}
\label{eq:Rq-affine-definition}
R_q(T)
:=
\#\left\{
I\subseteq[n]:
|I|=q,\
\conv(T_I)\cap\conv(T_{I^c})\neq\varnothing
\right\}.
\end{equation}

Another reason to consider conic partitions is their connection with
linear partitions.

\begin{definition}
Let $I\subset[n]$. A partition
$
[n]=I\sqcup I^c
$
is called \emph{linear} if there exists a linear functional
$u\colon\R^d\to\R$ such that

$$
u(t_i)>0\quad (i\in I),
\qquad
u(t_j)<0\quad (j\in I^c).
$$
Geometrically, a partition is linear if there exists a linear hyperplane
that strictly separates the sets $T_I$ and $T_{I^c}$.
\end{definition}

We say that a set of vectors $T=(y_1,\dots,y_n)\subset\R^d$ is in
\emph{general linear position} if each of its subsets of cardinality at
most $d$ is linearly independent.

\begin{statement}
\label{stat:cone-linear-separation}
Let $T=(y_1,\dots,y_n)\subset\R^d$ be in general linear position and let
$\varnothing\neq I\subsetneq[n]$. Then
$
\pos(T_I)\cap\pos(T_{I^c})\neq\{0\}
$
if and only if the partition
$
[n]=I\sqcup I^c
$
is not linear.
\end{statement}

\begin{proof}
If a linear hyperplane strictly separates $T_I$ and $T_{I^c}$,
then it also separates their positive hulls, and therefore these hulls
intersect only at the origin. Conversely, if

$$
\pos(T_I)\cap\pos(T_{I^c})=\{0\},
$$
then these finitely generated convex cones are closed, and the separation
theorem yields a linear hyperplane strictly separating them and hence
also the original sets of vectors.
\end{proof}

For $I=\varnothing$ or $I=[n]$, the original definition of a conic Radon
partition does not give a partition, since
$\pos(\varnothing)=\{0\}$. However, the formulation in terms of linear
separability admits a natural extension: we call the degenerate partition
$[n]\sqcup\varnothing$ linear if there exists a functional $u$ such that

$$
u(y_i)>0,\qquad i\in[n],
$$
that is, if all vectors lie in one open linear half-space.
Under general linear position, the nonexistence of such a functional is
equivalent to the condition

$$
\pos(T)=\R^d
\quad\Longleftrightarrow\quad
0\in\operatorname{int}\conv(T),
$$
and therefore it is natural to define the boundary partitions by

$$
Z_0(T)=Z_n(T)
:=
\mathbf 1_{\{\pos(T)=\R^d\}}
=
\mathbf 1_{\{0\in\operatorname{int}\conv(T)\}}.
$$
This definition of $Z_0$ is also consistent with the equivalent
definition of the quantities $Z_q(T)$ below in terms of the number of
intersected orthants.

For $I\subseteq[n]$, define the open orthant

$$
O_I
:=
\left\{
g\in\R^n:
g_i>0\ \text{for }i\in I,\quad
g_j<0\ \text{for }j\in I^c
\right\}.
$$

\begin{proposition}
\label{prop:cone-orthant}

Let $T=(t_1,\dots,t_n)\subset\R^d$ be in general linear position and let
$\varnothing\neq I\subsetneq[n].$ Then

$$
\pos(T_I)\cap\pos(T_{I^c})\neq\{0\}
\quad\Longleftrightarrow\quad
\Ker(T)\cap O_I\neq\varnothing.
$$
\end{proposition}

\begin{proof}
By definition,
$$
\begin{aligned}
&\pos(T_I)\cap\pos(T_{I^c})\neq\{0\}\\
&\quad\Longleftrightarrow\quad
\exists\,\alpha_i,\beta_j\ge0:
\qquad
0\neq
\sum_{i\in I}\alpha_i t_i
=
\sum_{j\in I^c}\beta_j t_j.
\end{aligned}
$$
By general linear position, the coefficients here may be taken to be
strictly positive, and therefore

$$
\begin{aligned}
&\pos(T_I)\cap\pos(T_{I^c})\neq\{0\}\\
&\quad\Longleftrightarrow\quad
\exists\,\alpha_i,\beta_j>0:
\qquad
\sum_{i\in I}\alpha_i t_i
-
\sum_{j\in I^c}\beta_j t_j
=0\\
&\quad\Longleftrightarrow\quad
\Ker(T)\cap O_I\neq\varnothing,
\end{aligned}
$$
where in the last equivalence one sets
$(g_1,\dots,g_n)\in\Ker(T)\cap O_I$ by

$$
g_i=\alpha_i\quad(i\in I),
\qquad
g_j=-\beta_j\quad(j\in I^c).
$$
\end{proof}

\paragraph{Main results.}
In this paper, we simultaneously consider unions of several random
walks and several random bridges.

\begin{definition}
A component of type $\mathsf W_w$ is a random walk with increments
$
X_1,\dots,X_w\in\R^d
$
and points
$
S_k=X_1+\cdots+X_k,
\ 1\le k\le w,
$
and a component of type $\mathsf B_b$ is a random bridge with
increments
$
Y_1,\dots,Y_{b+1}\in\R^d,
$
satisfying
$
Y_1+\cdots+Y_{b+1}=0,
$
and points
$
R_k=Y_1+\cdots+Y_k,
\ 1\le k\le b.
$
The endpoint $R_{b+1}=0$ is not included in the configuration.
\end{definition}

Let
$
\tau
=
(\mathsf W_{w_1},\dots,\mathsf W_{w_s},
 \mathsf B_{b_1},\dots,\mathsf B_{b_r})
$
be a collection of components consisting of $s$ walks and $r$ bridges.
We denote the total number of points under consideration by
$$
M=M(\tau)
:=
\sum_{a=1}^{s}w_a+\sum_{j=1}^{r}b_j.
$$
The configuration obtained by taking the union of the points of all
components is denoted by
$
T=T(\tau)=(T_1,\dots,T_M).
$

Define the symmetry group

$$
G_\tau
=
\prod_{a=1}^{s}B_{w_a}
\times
\prod_{j=1}^{r}S_{b_j+1},
$$
where $B_{w_a}$ is the hyperoctahedral group of signed permutations of
the increments of the $a$-th walk, and $S_{b_j+1}$ is the group of
permutations of the increments of the $j$-th bridge.

\begin{definition}
We say that the joint distribution of the increments of a configuration
of type $\tau$ is invariant under $G_\tau$ if it is unchanged under the
independent actions of the groups
$
B_{w_a}
$
on the increments of the walks and of the groups
$
S_{b_j+1}
$
on the increments of the bridges.
\end{definition}
Independence of the different components is not assumed. Within each
walk, the increments are symmetrically exchangeable, whereas within each
bridge they are simply exchangeable.

\begin{theorem}
\label{thm:general-level-polynomial}
Let the joint distribution of the increments of a configuration of type

$$
\tau
=
(\mathsf W_{w_1},\dots,\mathsf W_{w_s},
 \mathsf B_{b_1},\dots,\mathsf B_{b_r})
$$
be invariant under the group $G_\tau$.
Suppose that the configuration
$T_\tau=(T_1,\dots,T_M)\subset\R^d$
is in general linear position almost surely.

Then
\begin{equation}
\label{eq:main-general-formula}
\sum_{q=0}^{M}\E Z_q(T_\tau)u^q
=
2\sum_{i\ge0}
[t^{\,d+1+2i}]
\prod_{a=1}^{s}K_{w_a}(t,u)
\prod_{j=1}^{r}L_{b_j}(t,u),
\end{equation}
where the polynomials $K_w(t,u)$ and $L_b(t,u)$ are defined by the
generating functions

\begin{equation}
\label{eq:walk-component-gf}
\sum_{w\ge0}K_w(t,u)z^w
=
\frac{(1-u\rho)\rho^{(t-1)/2}}{\rho^t-u},
\end{equation}

\begin{equation}
\label{eq:bridge-component-gf}
\sum_{b\ge0}L_b(t,u)z^{b+1}
=
\frac{1-\rho^t}{t(\rho^t-u)},
\end{equation}
where $\rho=\frac{1-z}{1-uz}.$ In particular, each number
$\E Z_q(T_\tau)$ depends only on the dimension $d$ and the component
lengths
$
w_1,\dots,w_s,b_1,\dots,b_r,
$
and does not depend on the particular joint distribution of the
increments.
\end{theorem}

All generating-function identities are understood as identities of
formal power series.

If $1\le M\le d$, then all vectors $T_1,\dots,T_M$ are linearly
independent, and therefore $Z_q(T_\tau)=0$ for all $q$. The right-hand
side of \eqref{eq:main-general-formula} is also zero, since the degree in
$t$ of the product of the component polynomials does not exceed $M$.
In what follows, we therefore assume that $M\ge d+1$.

We also prove an analogous theorem for Radon partitions.

\begin{theorem}
Let $S_1,\dots,S_n$ be a random walk with exchangeable increments in
$\R^d$, and suppose that the points $S_1,\dots,S_n$ are almost surely in
general affine position. Then

$$
\mathbb{E} \sum_{q=0}^{n} R_q(S) u^q
=
2 \sum_{i \ge 0} [t^{d+1+2i}] C_{n-1}(t, u),
$$
where the polynomials $C_n(t,u)$ are defined by

$$
\sum_{n\ge0} C_n(t,u)z^{n+1}
=
-\frac{z}{t}\frac{\partial}{\partial z}
\log\!\left(
\frac{(1-uz)^{-t}-u(1-z)^{-t}}{1-u}
\right).
$$
\end{theorem}

\section{Intersections with Orthants and Averaging}

\subsection{The Space of Increments}

To each component, we associate the linear space of increments of that
component.
For a walk $\mathsf W_w$, this space is $\R^w$, while for a bridge
$\mathsf B_b$ it is the quotient space
$\R^{b+1}/\R\mathbf 1$, where $\mathbf 1=(1,\dots,1)$.
Thus, for a type
$\tau=(\mathsf W_{w_1},\dots,\mathsf W_{w_s},
\mathsf B_{b_1},\dots,\mathsf B_{b_r})$, put

$$
E=
\bigoplus_{a=1}^{s}\R^{w_a}
\oplus
\bigoplus_{j=1}^{r}
\left(\R^{b_j+1}/\R\mathbf 1\right).
$$
Since $\dim\R^{w_a}=w_a$ and
$\dim(\R^{b_j+1}/\R\mathbf 1)=b_j$, the dimension of the space of
increments is equal to the total number $M$ of points in the
configuration.

For a fixed collection of increments of all components, define a linear
map $X:E\to\R^d$. On a component $\mathsf W_w$, it is defined by the
conditions $Xe_k=X_k$, while on a component $\mathsf B_b$ it is defined
by the conditions $X[e_k]=Y_k$. The latter definition is well defined
because the bridge condition $Y_1+\cdots+Y_{b+1}=0$ means that the
corresponding map from $\R^{b+1}$ vanishes on the subspace
$\R\mathbf 1$.

Introduce the partial-sum vectors in the space $E$. Let $(e_{c,k})$ be
the standard basis of $\R^M$, indexed by the points of all components.
For a component
$c=\mathsf W_w$, put $f_k^{(c)}=e_1+\cdots+e_k$,
$1\le k\le w$, while for a component $c=\mathsf B_b$, put
$f_k^{(c)}=[e_1+\cdots+e_k]$, $1\le k\le b$.
The vectors $f_k^{(c)}$, taken over all components, form a basis of the
space $E$.

Define a linear isomorphism
$A:\R^M\to E$ by the conditions $Ae_{c,k}=f_k^{(c)}$.
Regarding the configuration $T=(T_1,\dots,T_M)$ as a linear map from
$\R^M$ to $\R^d$, we obtain
\begin{equation}
\label{eq:general-partial-sums}
T=XA.
\end{equation}
Indeed, $XAe_{c,k}=Xf_k^{(c)}=T_{c,k}$ for every component $c$ and
every index $k$.

In particular, for a single walk $\mathsf W_w$, the map $A$ is given by
the upper-triangular partial-sum matrix

$$
A=
\begin{pmatrix}
1&1&\cdots&1\\
0&1&\cdots&1\\
\vdots&\ddots&\ddots&\vdots\\
0&\cdots&0&1
\end{pmatrix}.
$$
Thus, $A$ defines the passage from increments to partial sums, while
$X$ contains the particular values of the increments.

\subsection{Cones Corresponding to Orthants}

According to Proposition~\ref{prop:cone-orthant}, for every nonempty
proper subset $I\subset[M]$, the condition

$$
\pos(T_I)\cap\pos(T_{I^c})\neq\{0\}
$$
is equivalent to the condition that $\Ker T$ intersects the open
orthant $O_I$.
Consequently, to count conic partitions, it is enough to determine how
many orthants intersect $\Ker T$. We now transfer this problem from
$\R^M$ to the increment space $E$.

For $I\subseteq[M]$, put $D_I:=A(O_I)\subseteq E$ and denote the
kernel of the increment map by $W:=\Ker X$. Since $T=XA$ and
$A:\R^M\to E$ is an isomorphism, we have
\begin{equation}
\label{eq:general-kernel-cones}
\Ker T\cap O_I\neq\varnothing
\quad\Longleftrightarrow\quad
W\cap D_I\neq\varnothing.
\end{equation}
Indeed, for $g\in\R^M$, the condition $g\in\Ker T$ is equivalent to
$XAg=0$, that is, $Ag\in W$, while the condition $g\in O_I$ is
equivalent to $Ag\in D_I$.

Let us describe the cones $D_I$ in the coordinates of the space $E$.
Let $x=(x^{(c)})_c\in E$, where $x^{(c)}$ denotes the component
corresponding to a walk or bridge $c$. For a walk
$c=\mathsf W_w$, write
$x^{(c)}=(x^{(c)}_1,\dots,x^{(c)}_w)$ and put
$x^{(c)}_{w+1}=0$. For a bridge $c=\mathsf B_b$, the component
$x^{(c)}$ is a class in $\R^{b+1}/\R\mathbf 1$; the differences
$x^{(c)}_k-x^{(c)}_{k+1}$ are well defined, since they do not change
when the same constant is added to all coordinates.

It follows from the definition of the map $A$ that $x\in D_I$ if and
only if, for every component $c$ and every index $k$ within this
component,

$$
x^{(c)}_k-x^{(c)}_{k+1}>0
\quad\text{if }(c,k)\in I,
\qquad
x^{(c)}_k-x^{(c)}_{k+1}<0
\quad\text{if }(c,k)\notin I.
$$
Indeed, if $x=Ag$ and $g=(g_{c,k})$, then
$g_{c,k}=x^{(c)}_k-x^{(c)}_{k+1}$. Thus, the cones $D_I$ are
determined by the signs of successive coordinate differences within
each component and depend only on the type $\tau$.

\subsection{The Group Action and Averaging}

Recall that the group
$G_\tau=\prod_{a=1}^{s}B_{w_a}\times
\prod_{j=1}^{r}S_{b_j+1}$
acts componentwise on the space $E$. On the components corresponding
to walks, this action is given by signed permutations of the
coordinates, while on the components corresponding to bridges, it is
given by ordinary permutations of the coordinates. The action on
$\R^{b+1}/\R\mathbf 1$ is well defined, since the subspace
$\R\mathbf 1$ is invariant under all permutations.

Let $\xi$ denote a fixed collection of increments, and let $g\xi$ be the
collection obtained by the action of an element $g\in G_\tau$. Under the
chosen convention for the action, the collection $g\xi$ corresponds to
the linear map $Xg:E\to\R^d$, and therefore the configuration of points
constructed from the transformed increments has the form
$T(g\xi)=XgA$.

If $W=\Ker X$, then
$\Ker(Xg)=g^{-1}W$, and for every $I\subseteq[M]$,
\begin{equation}
\label{eq:group-kernel-cones}
\Ker T(g\xi)\cap O_I\neq\varnothing
\quad\Longleftrightarrow\quad
W\cap gD_I\neq\varnothing.
\end{equation}
Indeed, if $v\in O_I$, then $Av\in D_I$, while the condition
$XgAv=0$ is equivalent to $gAv\in W$.

Thus, the group action on the increments can be transferred to the
fixed family of cones $(D_I)_{I\subseteq[M]}$, while leaving the
subspace $W$ unchanged. For a fixed collection of increments, define
the group average
\begin{equation}
\label{eq:general-group-average}
\begin{aligned}
\cZ_{\tau,d}(u;\xi)
&:=
\frac{1}{|G_\tau|}
\sum_{g\in G_\tau}
\sum_{q=0}^{M}Z_q(T(g\xi))u^q\\
&=
\frac{1}{|G_\tau|}
\sum_{g\in G_\tau}
\sum_{I\subseteq[M]}
u^{|I|}
\mathbf 1_{\{W\cap gD_I\neq\varnothing\}}.
\end{aligned}
\end{equation}
Here the second equality follows directly from the definition of $Z_q$
and the equivalence \eqref{eq:group-kernel-cones}.

\begin{proposition}
\label{prop:probability-to-group-average}
Suppose that the joint distribution of the increments is invariant under
$G_\tau$. Then

$$
\E\sum_{q=0}^{M}Z_q(T)u^q
=
\E\,\cZ_{\tau,d}(u;\xi).
$$
\end{proposition}

\begin{proof}
Since the distribution of the increments is invariant under the group
action, for every $g\in G_\tau$ the configurations $T(g\xi)$ and
$T(\xi)=T$ have the same distribution. Therefore,

$$
\E\sum_qZ_q(T)u^q
=
\frac{1}{|G_\tau|}
\sum_{g\in G_\tau}
\E\sum_qZ_q(T(g\xi))u^q
=
\E\,\cZ_{\tau,d}(u;\xi).
$$
\end{proof}

Consequently, to prove the main theorem, it is enough to show that the
polynomial $\cZ_{\tau,d}(u;\xi)$ does not depend on the choice of the
increment collection $\xi$, provided that all configurations in its
$G_\tau$-orbit are in general linear position, and then to compute this
polynomial for an arbitrary such collection.

\section{The Coxeter Arrangement and the Decomposition into Faces}

\subsection{The Product of Arrangements of Types $A$ and $B$}

On a component $\mathsf W_w$, consider the hyperplane arrangement of
type $B_w$ consisting of the hyperplanes $x_i=0$ and
$x_i=\pm x_j$, where $1\le i<j\le w$, and denote it by
$\cB_w$. On a component $\mathsf B_b$, consider the arrangement of
type $A_b$ consisting of the hyperplanes $x_i=x_j$ in the space
$\R^{b+1}/\R\mathbf 1$, and denote it by $\cA_b$.

In the space

$$
E=
\bigoplus_{a=1}^{s}\R^{w_a}
\oplus
\bigoplus_{j=1}^{r}
\left(\R^{b_j+1}/\R\mathbf 1\right),
$$
consider the product of these arrangements:
\begin{equation}
\label{eq:product-arrangement}
\cA_\tau
=
\prod_{a=1}^{s}\cB_{w_a}
\times
\prod_{j=1}^{r}\cA_{b_j}.
\end{equation}
Its chambers are products of chambers of the corresponding arrangements
of types $A$ and $B$.

\subsection{Euler Decomposition}

Recall that the cone $D_I$ is defined by the signs of the successive
differences $x_k^{(c)}-x_{k+1}^{(c)}$ within each component, with
$x_{w+1}^{(c)}=0$ for a walk. Therefore, every cone $D_I$ is an
intersection of half-spaces bounded by hyperplanes of the corresponding
arrangement of type $A$ or $B$. Consequently, every cone $D_I$ is a
disjoint union of relatively open faces of the arrangement
$\cA_\tau$; see the example in Figure~1.

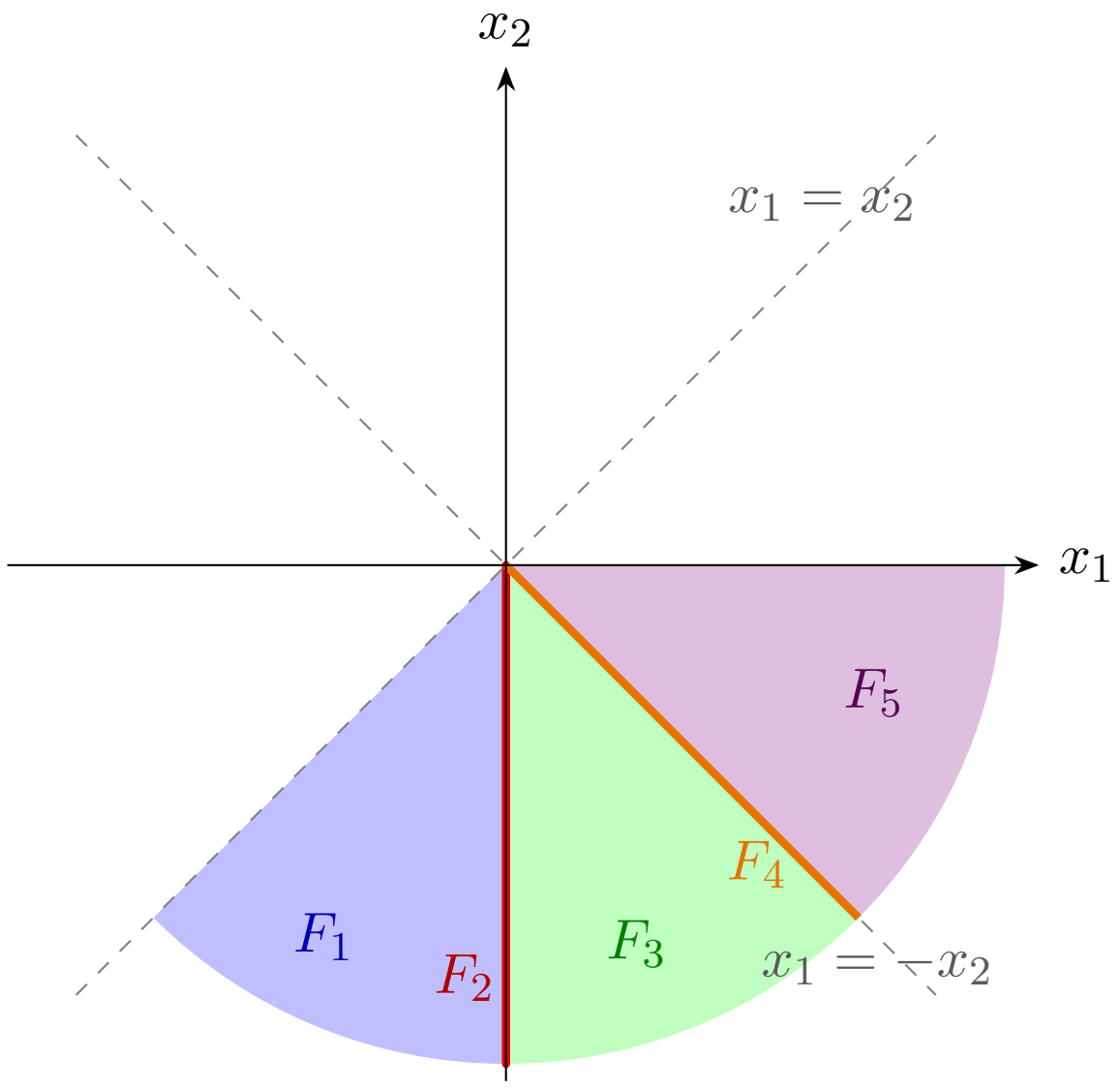
\begin{figure}[ht]
\centering
\begin{tikzpicture}[scale=2.35,>=Stealth]
  \fill[blue!25]   (0,0)--(225:1.45) arc (225:270:1.45)--cycle;
  \fill[green!25]  (0,0)--(270:1.45) arc (270:315:1.45)--cycle;
  \fill[violet!25] (0,0)--(315:1.45) arc (315:360:1.45)--cycle;

  \draw[gray,dashed] (-1.25,-1.25)--(1.25,1.25);
  \draw[gray,dashed] (-1.25,1.25)--(1.25,-1.25);

  \draw[red!90!black, ultra thick, line cap=round] (0,0) -- (270:1.45);
  \draw[orange!90!black,ultra thick] (0,0)--(315:1.45);

  \draw[->] (-1.45,0)--(1.55,0) node[right] {$x_1$};
  \draw[->] (0,-1.5)--(0,1.45) node[above] {$x_2$};

  \node[blue!70!black] at (-0.53,-1.08) {$F_1$};
  \node[red!70!black] at (-0.12,-1.20) {$F_2$};
  \node[green!50!black] at (0.38,-1.10) {$F_3$};
  \node[orange!90!black] at (0.73,-0.87) {$F_4$};
  \node[violet!70!black] at (1.07,-0.37) {$F_5$};

  \node[gray!70!black] at (0.92,1.05) {$x_1=x_2$};
  \node[gray!70!black] at (1.08,-1.16) {$x_1=-x_2$};
\end{tikzpicture}
\caption{An example, for $n=2$, of the decomposition of the cone
$D_{\{1\}}$ into five faces of the arrangement $B_2$.}
\label{fig:B2-faces}
\end{figure}

Denote by $\mathcal L(\cA_\tau)$ the set of all flats obtained as
intersections of hyperplanes from $\cA_\tau$, including the whole space
$E$. We say that a linear subspace $W\subseteq E$ of codimension $d$ is
in general position with respect to $\cA_\tau$ if, for every
$Q\in\mathcal L(\cA_\tau)$,
\begin{equation}
\label{eq:arrangement-general-position}
\dim(W\cap Q)=(\dim Q-d)^+.
\end{equation}
Here $a^+:=\max(a,0)$.

\begin{lemma}
\label{lem:general-position-for-arrangement}
Suppose that for every $g\in G_\tau$, the configuration $T(g\xi)$ is in
general linear position. Then $W=\Ker X$ is in general position with
respect to $\cA_\tau$.
\end{lemma}

\begin{proof}
The statement follows by the same argument as
\cite[Lemma~3.3]{KVZ2017faces}.
In that paper, the bridge components are considered in the spaces
$\R^{b+1}$ together with the invariant hyperplanes
$\mathbf 1^\perp$. After taking the quotient by the directions
$\R\mathbf 1$, these hyperplanes are naturally identified with the
spaces $\R^{b+1}/\R\mathbf 1$ used here.
Under this identification, the subspace $(\Ker A)\cap L$ from
\cite{KVZ2017faces} is transformed into $W=\Ker X$, while the
general-position condition from the cited lemma takes the form
\eqref{eq:arrangement-general-position}.
\end{proof}

Here and below, by faces of the arrangement $\cA_\tau$, we mean
relatively open faces.

\begin{lemma}
\label{lem:general-euler-decomposition}
Let $D\subseteq E$ be an open polyhedral cone that is a union of
relatively open faces of the arrangement $\cA_\tau$.
Let $W\subseteq E$ be in general position with respect to
$\cA_\tau$ and have codimension $d$.
Then

$$
\mathbf 1_{\{W\cap D\neq\varnothing\}}
=
\sum_{\substack{
F\subseteq D\\
F\text{ is a face of }\cA_\tau
}}
(-1)^{M-\dim F}
\mathbf 1_{\{W\cap F\neq\varnothing\}}.
$$
\end{lemma}

\begin{proof}
If $W\cap D=\varnothing$, then
$W\cap F=\varnothing$ for every face $F\subseteq D$, and both sides
of the equality are zero.
Now suppose that $W\cap D\neq\varnothing$. Since $M\ge d+1$, we
have $\dim W=M-d\ge1$. Choose an arbitrary Euclidean inner product on
$W$ and denote its unit sphere by $\mathbb S(W)$. The cone $W\cap D$
is a nonempty open pointed convex cone in $W$, and therefore its
spherical section $(W\cap D)\cap\mathbb S(W)$ is homeomorphic to an
open ball of dimension $\dim W-1$.
Since $D$ is a union of relatively open faces of the arrangement
$\cA_\tau$, we have the finite cell decomposition

$$
(W\cap D)\cap\mathbb S(W)
=
\bigsqcup_{\substack{F\subseteq D\\W\cap F\neq\varnothing}}
W\cap F\cap\mathbb S(W).
$$
The general position of $W$ with respect to $\cA_\tau$ implies that
every nonempty cell $W\cap F\cap\mathbb S(W)$ is homeomorphic to an
open ball of dimension $\dim F-d-1$. By the additivity of the compactly
supported Euler characteristic, we obtain

$$
(-1)^{M-d-1}
=
\sum_{\substack{F\subseteq D\\W\cap F\neq\varnothing}}
(-1)^{\dim F-d-1}.
$$
Multiplying both sides by $(-1)^{M-d-1}$ yields the required equality.
\end{proof}

Apply Lemma~\ref{lem:general-euler-decomposition} to every cone $gD_I$
on the right-hand side of \eqref{eq:general-group-average}. For a
relatively open face $F$ of the arrangement $\cA_\tau$, put

$$
\Omega(F,u)
:=
\sum_{g\in G_\tau}
\sum_{I\subseteq[M]}
u^{|I|}
\mathbf 1_{\{F\subseteq gD_I\}}.
$$
Then
\begin{equation}
\label{eq:general-average-over-faces}
\cZ_{\tau,d}(u;\xi)
=
\frac1{|G_\tau|}
\sum_F
(-1)^{M-\dim F}
\mathbf 1_{\{W\cap F\neq\varnothing\}}
\Omega(F,u),
\end{equation}
where the sum is taken over all faces of the arrangement $\cA_\tau$.

\section{Combinatorics of Faces}

\subsection{Encoding Faces by Words}

The arrangement $\cA_\tau$ is a product of the Coxeter arrangements of the individual components, and therefore each of its faces is a product of faces of types $B$ and $A$.
We first describe the faces of each component separately and determine which cones $D_I$ contain them.

Recall that the cones $D_I$ are defined by strict sign conditions on successive coordinate differences within each component.
Therefore, for each face, we need to know the ordering of the coordinates and determine whether any two adjacent coordinates may coincide identically on the entire face.
For convenience in recording equalities and the ordering of coordinates on a face, we use finite words.

\paragraph{Faces of walk components.}

Consider the hyperplane arrangement $\cB_w$ in the space $\R^w$ defined by the equations

$$
x_i=0,\qquad x_i=x_j,\qquad x_i=-x_j,
\qquad 1\le i<j\le w.
$$
Let $F$ be a relatively open face of the arrangement $\cB_w$ of dimension $r$, and choose an arbitrary point
$x=(x_1,\dots,x_w)\in F$. Among the nonzero absolute values of its coordinates, there are exactly $r$ distinct values; write them in increasing order:

$$
0<\lambda_1<\cdots<\lambda_r.
$$
Associate with the face $F$ the word

$$
c(F)=(c_1,\dots,c_w)
\in\{-r,\dots,-1,0,1,\dots,r\}^w,
$$
according to the rule

$$
c_i=
\begin{cases}
0,  & x_i=0,\\
a,  & x_i=\lambda_a,\\
-a, & x_i=-\lambda_a.
\end{cases}
$$
Since every face is defined by a system of equations and inequalities comparing the coordinates $x_i$ pairwise and up to sign, the definition of the word of the face $F$ does not depend on the choice of a particular point $x$ in this face.

The map $F\mapsto c(F)$ defines a bijection between the $r$-dimensional faces of the arrangement $\cB_w$ and the words $c\in\{-r,\dots,r\}^w$ in which every nonzero absolute value $1,\dots,r$ occurs at least once.
Indeed, since each of the numbers $\lambda_1,\dots,\lambda_r$ is the absolute value of some coordinate of the point $x$, every number $1,\dots,r$ occurs among $|c_1|,\dots,|c_w|$.
Conversely, let $c=(c_1,\dots,c_w)\in\{-r,\dots,r\}^w$, and suppose that every number $1,\dots,r$ occurs among $|c_1|,\dots,|c_w|$. Then the word $c$ defines the face

$$
F_c=
\left\{
x\in\R^w:
\begin{array}{l}
x_i=0\ \text{if }c_i=0,\\
x_i=\operatorname{sgn}(c_i)\lambda_{|c_i|}
   \ \text{if }c_i\neq0,\\
0<\lambda_1<\cdots<\lambda_r
\end{array}
\right\}.
$$
The condition that each of the numbers $1,\dots,r$ occurs guarantees that the dimension of this face is $r$.

Thus, the word $c(F)$ completely encodes the signs and the relative ordering of the coordinates on the face.
In particular, for $x\in F_c$, we have
$x_i<x_j$ if and only if $c_i<c_j$.

For a word $c=(c_1,\dots,c_n)$, denote by
$
c\cdot0:=c_1\cdots c_n0
$
the word obtained by appending the final letter $0$.
Recall that we always set $x_{n+1}=0$; appending the final zero letter is equivalent to appending the final zero coordinate.

\paragraph{Faces of bridge components.}

Now consider the arrangement $\cA_b$ in the space
$\R^{b+1}/\R\mathbf 1$. It consists of the hyperplanes
$x_i=x_j$, where $1\le i<j\le b+1$.
Let $F$ be a face of this arrangement, and choose an arbitrary representative
$x=(x_1,\dots,x_{b+1})\in\R^{b+1}$ of a point $[x]\in F$.
Suppose that the coordinates $x_1,\dots,x_{b+1}$ take exactly $r$ distinct values, and write them in increasing order:

$$
\lambda_1<\cdots<\lambda_r.
$$
Associate with the face $F$ the word

$$
c(F)=(c_1,\dots,c_{b+1})\in[r]^{b+1},
$$
by setting $c_i=a$ if $x_i=\lambda_a$.

The word does not depend either on the choice of a point of the face or on the choice of its representative in $\R^{b+1}$: as in the preceding case, the equalities between coordinates and the ordering of their distinct values are constant on a relatively open face, while adding the same constant to all coordinates changes neither the equalities nor the ordering.

Since simultaneously adding the same constant to all $\lambda_a$ does not change the class $[x]$, the dimension of this face is $r-1$.
As in the case of walks, the map $F\mapsto c(F)$ defines a bijection between the $(r-1)$-dimensional faces of the arrangement $\cA_b$ and the words $c\in[r]^{b+1}$ in which every letter from $[r]$ occurs.
Conversely, every surjective word
$c=(c_1,\dots,c_{b+1})\in[r]^{b+1}$ defines the face

$$
F_c=
\left\{
[x]\in\R^{b+1}/\R\mathbf 1:
x_i=\lambda_{c_i},\
\lambda_1<\cdots<\lambda_r
\right\}.
$$
As in the case of the hyperplane arrangement of type $B$, the ordering of the symbols agrees with the ordering of the coordinates:

$$
x_i<x_j
\quad\Longleftrightarrow\quad
c_i<c_j.
$$

\paragraph{Smirnov words and the cones $D_I$.}

Recall that the cones $D_I$ are defined by strict signs of successive coordinate differences within each component.
For a face encoded by a word $c$, the sign of such a difference is determined by comparing the corresponding adjacent letters of the word.
If these letters are equal, then the difference vanishes identically on the entire face, and therefore the face is not contained in any of the open cones $D_I$.

\begin{definition}
A word $a=a_1\cdots a_m$ is called a
\emph{Smirnov word} if $a_k\neq a_{k+1}$ for every $1\le k<m$.
The number of descents of the word $a$ is defined by

$$
\des(a)
:=
\#\{k\in\{1,\dots,m-1\}:a_k>a_{k+1}\}.
$$
\end{definition}

Words with no two equal adjacent letters are commonly called Smirnov words.
Their generating functions with respect to ascents, descents, and levels were already studied by Carlitz, Scoville, and Vaughan
\cite{CarlitzScovilleVaughan}; symmetric enumerators of Smirnov words by the number of descents were considered by Shareshian and Wachs
\cite[Theorem~7.2]{ShareshianWachs}, and their cyclic analogues by Ellzey and Wachs~\cite[formula~(1.11)]{EllzeyWachs}.

Let $F$ be a face of the arrangement $\cA_\tau$.
Since $\cA_\tau$ is a product of the arrangements of the individual components, the face $F$ has a unique representation of the form

$$
F=
\prod_{a=1}^{s}F_{c^{(a)}}
\times
\prod_{j=1}^{r}F_{c^{(j)}},
$$
where $c^{(a)}$ is the face word of the walk component
$\mathsf W_{w_a}$, while $c^{(j)}$ encodes the face of the bridge component
$\mathsf B_{b_j}$.

\begin{statement}
\label{stat:faces-in-descent-cones}
The face $F$ is contained in some cone $D_I$ if and only if, for every walk component, the word
$c^{(a)}\mathbin{\cdot}0$ is a Smirnov word, and, for every bridge component, the word $c^{(j)}$ is a Smirnov word.
In this case, the cone $D_I$ containing $F$ is uniquely determined, and

$$
|I|
=
\sum_{a=1}^{s}
\des\bigl(c^{(a)}\mathbin{\cdot}0\bigr)
+
\sum_{j=1}^{r}
\des\bigl(c^{(j)}\bigr).
$$
\end{statement}

\begin{proof}
First consider a walk component $\mathsf W_{w_a}$.
For the corresponding face, the sign of the difference $x_k-x_{k+1}$, where by convention $x_{w_a+1}=0$, is determined by comparing
$c^{(a)}_k$ and $c^{(a)}_{k+1}$.
If the adjacent symbols are equal, this difference vanishes identically; otherwise, it is positive exactly when
$c^{(a)}_k>c^{(a)}_{k+1}$.
Consequently, the component face is contained in one of the open cones $D_I$ if and only if the word
$c^{(a)}\mathbin{\cdot}0$ is a Smirnov word.
The argument for a bridge component is the same, but without appending a final zero.

If all the indicated words are Smirnov words, then the signs of all successive differences are nonzero and uniquely determine the set $I$: an index belongs to $I$ exactly when the corresponding pair of symbols forms a descent.
Summing the numbers of descents over all components gives the required formula for $|I|$.
\end{proof}

\paragraph{Multiplicity vectors and face orbits.}
\label{par:multiplicity-vectors}

In the definition of $\Omega(F,u)$, the condition
$F\subseteq gD_I$ is equivalent to the inclusion
$g^{-1}F\subseteq D_I$.
Therefore, when summing over $g\in G_\tau$, it is natural first to
describe the orbit of the face $F$ and its stabilizer: the orbit
determines which faces arise in the form $g^{-1}F$, while the order of
the stabilizer determines the multiplicity with which each of them
occurs.

First, let a word
$c=(c_1,\dots,c_w)\in\{-r,\dots,r\}^w$
encode an $r$-dimensional face $F_c$ of the arrangement $\cB_w$.
Put

$$
I_0(c):=\{i:c_i=0\},
\qquad
I_a(c):=\{i:|c_i|=a\},
\quad 1\le a\le r,
$$
and define the multiplicity vector

$$
\gamma(c)
:=
(\gamma_0;\gamma_1,\dots,\gamma_r),
\qquad
\gamma_a:=|I_a(c)|.
$$
Thus, $\gamma_0$ is the number of coordinates that vanish identically
on the face, while $\gamma_a$ is the number of coordinates whose
absolute value is $\lambda_a$.

If a word $c=(c_1,\dots,c_{b+1})\in[r]^{b+1}$ encodes an
$(r-1)$-dimensional face $F_c$ of the arrangement $\cA_b$, put

$$
I_a(c):=\{i:c_i=a\},
\qquad
\gamma(c):=(\gamma_1,\dots,\gamma_r),
\qquad
\gamma_a:=|I_a(c)|.
$$
In this case, $\gamma_a$ is the size of the block of coordinates taking
the $a$-th value in increasing order on the face.

\begin{proposition}
\label{prop:face-orbits}
Two $r$-dimensional faces $F_c$ and $F_{c'}$ of the arrangement
$\cB_w$ belong to the same orbit of the group $B_w$ if and only if
$\gamma(c)=\gamma(c')$. Moreover,

$$
|\Stab_{B_w}(F_c)|
=
2^{\gamma_0}\gamma_0!
\prod_{a=1}^{r}\gamma_a!.
$$
Similarly, two $(r-1)$-dimensional faces $F_c$ and $F_{c'}$ of the
arrangement $\cA_b$ belong to the same orbit of the group $S_{b+1}$ if
and only if $\gamma(c)=\gamma(c')$, and

$$
|\Stab_{S_{b+1}}(F_c)|
=
\prod_{a=1}^{r}\gamma_a!.
$$
\end{proposition}

\begin{proof}
In both cases, the group action permutes the coordinates without
changing the sizes of the blocks corresponding to the different levels.
In type $B$, independent sign changes are additionally allowed, but
they also preserve the zero block and the cardinalities of the sets of
coordinates having each fixed absolute value. It follows that faces in
the same orbit have the same multiplicity vectors.

Conversely, suppose that the multiplicity vectors of two faces coincide.
For each $a\in[r]$, choose a bijection between the corresponding
coordinate blocks $I_a$ and combine these bijections into a single
permutation. In type $A$, the resulting permutation immediately maps one
face to the other. In type $B$, it may then be followed by independent
sign changes of the coordinates so as to match the signs of the
corresponding symbols in the words $c$ and $c'$. Thus, equality of the
multiplicity vectors is sufficient for the faces to belong to the same
orbit.

It remains to compute the stabilizers. In type $A$, the coordinates may
be permuted arbitrarily within each block $I_a(c)$, which gives
$\prod_{a=1}^{r}\gamma_a!$ elements. In type $B$, the same holds for
every nonzero block, while the zero coordinates additionally admit
independent sign changes. Their contribution is
$2^{\gamma_0}\gamma_0!$, which gives the stated formula.
\end{proof}

This proposition also yields the following explicit formula for the
full stabilizer:

$$
|\Stab(F)|
=
\prod_{a=1}^{s}
\left(
2^{\gamma^{(a)}_0}\gamma^{(a)}_0!
\prod_{p\ge1}\gamma^{(a)}_p!
\right)
\prod_{j=1}^{r}
\left(
\prod_{\ell\ge1}\gamma^{(j)}_\ell!
\right).
$$
In particular, the order of the stabilizer depends only on the
multiplicity vectors $\gamma$ of the component faces.

\subsection{The Weight of a Face}

Recall that, for a face $F$ of the arrangement $\cA_\tau$, we defined

$$
\Omega(F,u)
:=
\sum_{g\in G_\tau}
\sum_{I\subseteq[M]}
u^{|I|}
\mathbf 1_{\{F\subseteq gD_I\}}.
$$
This quantity takes into account all ways in which transforms of the
face $F$ may lie inside the cones $D_I$, with the cone $D_I$ assigned
the weight $u^{|I|}$. For a walk component and a multiplicity vector
$\gamma=(\gamma_0;\gamma_1,\dots,\gamma_p)$, put

$$
\omega_{\mathrm B}(\gamma,u)
:=
\sum_{\substack{
c\in\{-p,\dots,p\}^{w}\\
\gamma(c)=\gamma\\
c\mathbin{\cdot}0\text{ is a Smirnov word}
}}
u^{\des(c\mathbin{\cdot}0)}.
$$
Similarly, for a bridge component and a multiplicity vector
$\gamma=(\gamma_1,\dots,\gamma_\ell)$, put

$$
\omega_{\mathrm A}(\gamma,u)
:=
\sum_{\substack{
c\in[\ell]^{b+1}\\
\gamma(c)=\gamma\\
c\text{ is a Smirnov word}
}}
u^{\des(c)}.
$$
The polynomials $\omega_{\mathrm B}(\gamma,u)$ and
$\omega_{\mathrm A}(\gamma,u)$ are the descent-generating polynomials
of Smirnov words with a fixed multiplicity vector.

Let the face $F$ have the decomposition

$$
F=
\prod_{a=1}^{s}F_{c^{(a)}}
\times
\prod_{j=1}^{r}F_{c^{(j)}},
$$
where $c^{(a)}$ encodes the face of the walk component
$\mathsf W_{w_a}$, while $c^{(j)}$ encodes the face of the bridge
component $\mathsf B_{b_j}$. Denote the corresponding multiplicity
vectors by $\gamma^{(a)}$ and $\gamma^{(j)}$.

\begin{proposition}
\label{prop:face-weight-factorization}
For every face $F$ of the arrangement $\cA_\tau$, we have
\begin{equation}
\label{eq:general-face-weight}
\Omega(F,u)
=
|\Stab(F)|
\prod_{a=1}^{s}
\omega_{\mathrm B}\bigl(\gamma^{(a)},u\bigr)
\prod_{j=1}^{r}
\omega_{\mathrm A}\bigl(\gamma^{(j)},u\bigr),
\end{equation}
where $\Stab(F)$ denotes the stabilizer of the face $F$ in the group
$G_\tau$.
\end{proposition}

\begin{proof}
From the definition of $\Omega(F,u)$ and the equivalence

$$
F\subseteq gD_I
\quad\Longleftrightarrow\quad
g^{-1}F\subseteq D_I,
$$
we obtain

$$
\Omega(F,u)
=
\sum_{g\in G_\tau}
\sum_{I\subseteq[M]}
u^{|I|}
\mathbf 1_{\{g^{-1}F\subseteq D_I\}}.
$$
The map $g\mapsto g^{-1}F$ maps the group $G_\tau$ onto the orbit
$G_\tau F$, and every face in this orbit has exactly
$|\Stab(F)|$ preimages. Therefore,

$$
\Omega(F,u)
=
|\Stab(F)|
\sum_{F'\in G_\tau F}
\sum_{I\subseteq[M]}
u^{|I|}
\mathbf 1_{\{F'\subseteq D_I\}}.
$$
By Proposition~\ref{prop:face-orbits}, the orbit $G_\tau F$ consists
precisely of products of component faces whose words have the same
multiplicity vectors $\gamma^{(a)}$ and $\gamma^{(j)}$ as the words of
the original face.
By Statement~\ref{stat:faces-in-descent-cones}, for a fixed face $F'$,
the inner sum over $I$ is zero if at least one of the words encoding its
components is not a Smirnov word. If all the words are Smirnov words,
then there exists a unique cone $D_I$ containing $F'$, and in this case

$$
u^{|I|}
=
\prod_{a=1}^{s}
u^{\des(c^{(a)}\mathbin{\cdot}0)}
\prod_{j=1}^{r}
u^{\des(c^{(j)})}.
$$
The action of the group $G_\tau$ is componentwise, and therefore the sum
over all faces in the orbit factorizes into a product of independent
sums over the components. By the definitions of these sums, we obtain

$$
\sum_{F'\in G_\tau F}
\sum_{I\subseteq[M]}
u^{|I|}
\mathbf 1_{\{F'\subseteq D_I\}}
=
\prod_{a=1}^{s}
\omega_{\mathrm B}\bigl(\gamma^{(a)},u\bigr)
\prod_{j=1}^{r}
\omega_{\mathrm A}\bigl(\gamma^{(j)},u\bigr).
$$
Substituting this equality into the preceding formula for
$\Omega(F,u)$ gives \eqref{eq:general-face-weight}.
\end{proof}

\subsection{Symmetry of the Weights}

The following property of the weights is crucial for grouping faces
according to their linear spans.

\begin{lemma}
\label{lem:general-level-symmetry}
The polynomial $\omega_{\mathrm B}(\gamma,u)$ is symmetric in
$\gamma_1,\dots,\gamma_r$ with $\gamma_0$ fixed.
The polynomial $\omega_{\mathrm A}(\gamma,u)$ is symmetric in
$\gamma_1,\dots,\gamma_r$.
\end{lemma}

\begin{proof}
It is enough to prove invariance under interchanging two adjacent
entries $\gamma_a$ and $\gamma_{a+1}$.

First consider the type-$A$ case. Let $c$ be a Smirnov word.
Partition all occurrences of the letters $a$ and $a+1$ into maximal
subwords consisting only of these two letters. Since the word is a
Smirnov word, the letters alternate within each such subword. In
subwords of odd length, interchange $a$ and $a+1$, while leaving the
subwords of even length unchanged.

The resulting transformation is an involution and preserves the
Smirnov property. It also preserves the number of descents. Indeed,
an alternating subword of length $2j+1$ contains exactly $j$ descents,
regardless of its first letter. Comparisons at the boundaries of the
subword also remain unchanged: every external letter is either smaller
than both letters $a,a+1$ or larger than both of them.

In every subword of even length, the letters $a$ and $a+1$ occur
equally often. In a subword of odd length, one of them occurs once more
than the other, and the constructed involution changes this letter into
the other one. As a result, the total multiplicities of the letters
$a$ and $a+1$ are interchanged, while the multiplicities of all other
letters are preserved. Thus, we obtain a descent-preserving bijection
between words with multiplicity vectors

$$
(\gamma_1,\dots,\gamma_a,\gamma_{a+1},\dots,\gamma_r)
\quad\text{and}\quad
(\gamma_1,\dots,\gamma_{a+1},\gamma_a,\dots,\gamma_r).
$$

For type $B$, apply the same transformation simultaneously to the
maximal subwords whose letters belong to the pairs
$\{a,a+1\}$ and $\{-(a+1),-a\}$. In subwords of odd length, perform
the interchanges

$$
a\longleftrightarrow a+1,
\qquad
-(a+1)\longleftrightarrow -a,
$$
while leaving subwords of even length unchanged. The symbol $0$
appended at the end of the word belongs to neither of these pairs and
therefore remains fixed.

As in the type-$A$ case, this transformation is an involution, preserves
the Smirnov property of the word $c\mathbin{\cdot}0$, and preserves its
number of descents. At the same time, it interchanges the total
multiplicities of the absolute levels $a$ and $a+1$, while preserving
$\gamma_0$ and all other entries of the multiplicity vector.
Consequently, $\omega_{\mathrm B}(\gamma,u)$ is also invariant under
interchanging $\gamma_a$ and $\gamma_{a+1}$.
\end{proof}

\begin{corollary}
\label{cor:omega-depends-on-flat}
If two faces $F$ and $F'$ of the arrangement $\cA_\tau$ have the same
linear span, then $\Omega(F,u)=\Omega(F',u)$.
\end{corollary}

\begin{proof}
For a component of type $A$, the family
$
\{I_1(c),\dots,I_r(c)\}
$
defines a partition of the coordinate indices into classes of equal
values. The linear span of the face determines this partition as an
unordered family of sets, but does not determine the ordering of the
corresponding values $\lambda_1<\cdots<\lambda_r$. Consequently, if
the faces $F_c$ and $F_{c'}$ have the same linear span, then there
exists a permutation $\pi\in S_r$ such that

$$
I_a(c')=I_{\pi(a)}(c),\qquad 1\le a\le r.
$$
In particular, their multiplicity vectors differ only by a permutation
of their entries:

$$
\gamma_a(c')=\gamma_{\pi(a)}(c).
$$

For a component of type $B$, the linear span of the face determines the
set $I_0(c)$ of zero coordinates and the unordered family of nonzero
sets
$
\{I_1(c),\dots,I_r(c)\},
$
within which the coordinates are related by equations of the form
$x_i=\pm x_j$. When passing between faces with the same linear span,
the ordering of the positive absolute values may change; moreover, the
signs of all coordinates within one set $I_a(c)$ may be changed
simultaneously. Neither of these operations changes the cardinalities
of the sets. Thus, for some permutation $\pi\in S_r$, we have

$$
I_0(c')=I_0(c),\qquad
|I_a(c')|=|I_{\pi(a)}(c)|,\qquad 1\le a\le r.
$$

That is, the entry $\gamma_0$ remains unchanged, while the entries
$\gamma_1,\dots,\gamma_r$ are merely permuted.

By Lemma~\ref{lem:general-level-symmetry}, the corresponding polynomials
$\omega_{\mathrm A}$ and $\omega_{\mathrm B}$ coincide. The order of
the stabilizer also remains unchanged, since the formulas

$$
|\Stab_{B_w}(F_c)|
=
2^{\gamma_0}\gamma_0!\prod_{a=1}^{r}\gamma_a!,
\qquad
|\Stab_{S_{b+1}}(F_c)|
=
\prod_{a=1}^{r}\gamma_a!
$$
are symmetric in $\gamma_1,\dots,\gamma_r$. The statement now follows
from formula~\eqref{eq:general-face-weight}.
\end{proof}

Corollary~\ref{cor:omega-depends-on-flat} shows that the polynomial
$\Omega(F,u)$ is the same for all faces with the same linear span.
Accordingly, we write
$
\Omega(L,u):=\Omega(F,u),
$
where $F$ is an arbitrary face of the arrangement $\cA_\tau$ such that
$\Span F=L$.

\section{Grouping by Flats and Zaslavsky's Theorem}

Recall that after decomposing the cones $D_I$ into faces of the
arrangement $\cA_\tau$, we obtained the formula
\begin{equation}
\label{eq:general-average-over-faces-recall}
\cZ_{\tau,d}(u;\xi)
=
\frac1{|G_\tau|}
\sum_F
(-1)^{M-\dim F}
\mathbf 1_{\{W\cap F\neq\varnothing\}}
\Omega(F,u),
\end{equation}
where the sum is taken over all faces of the arrangement
$\cA_\tau$.

By Corollary~\ref{cor:omega-depends-on-flat}, the polynomial
$\Omega(F,u)$ is the same for all faces with the same linear span.
This allows us to group the terms in
\eqref{eq:general-average-over-faces-recall} according to the flats
$L\in\mathcal L(\cA_\tau)$.

Fix such a flat $L$. The faces $F$ satisfying
$\Span F=L$ are the chambers of the hyperplane arrangement induced
on $L$. This arrangement consists of the hyperplanes
$H\cap L$, where $H\in\cA_\tau$ and $L\not\subseteq H$.
Denote by

$$
R_{\tau,d}(L)
:=
\#\left\{
F:
\Span F=L,\quad
W\cap F\neq\varnothing
\right\}
$$
the number of chambers of the arrangement induced on $L$ that are
intersected by the subspace $W\cap L$.
All faces with linear span $L$ have dimension $\dim L$, and
$\Omega(F,u)=\Omega(L,u)$ for each of them. Grouping the terms in
\eqref{eq:general-average-over-faces-recall} gives
\begin{equation}
\label{eq:general-flat-formula}
\cZ_{\tau,d}(u;\xi)
=
\frac1{|G_\tau|}
\sum_{L\in\mathcal L(\cA_\tau)}
(-1)^{M-\dim L}
\Omega(L,u)R_{\tau,d}(L).
\end{equation}

Thus, in order to compute $\cZ_{\tau,d}(u;\xi)$, it remains to find
the numbers $R_{\tau,d}(L)$. They are computed using the following
standard consequence of Zaslavsky's theorem.

\begin{lemma}
\label{lem:zaslavsky-generic-section}
Let $\cA$ be a central hyperplane arrangement in a vector space of
dimension $m$, and write its characteristic polynomial as

$$
\chi_{\cA}(t)
=
\sum_{k=0}^{m}
(-1)^{m-k}a_k t^k.
$$
Let $U$ be a linear subspace of codimension $d<m$ that is in general
position with respect to $\cA$. Then the number of chambers of
$\cA$ intersected by the subspace $U$ is
\begin{equation}
\label{eq:zaslavsky-generic-section}
2\sum_{i\ge0}a_{d+1+2i}.
\end{equation}
\end{lemma}

\begin{proof}
This statement follows from Zaslavsky's theorem applied to the
hyperplane arrangement induced on the subspace $U$; see, for example,
\cite[Lemma~3.1]{KVZ2017weyl}.
\end{proof}

To apply Lemma~\ref{lem:zaslavsky-generic-section}, we need to find the
characteristic polynomial of the arrangement induced on the flat $L$.
Since $\cA_\tau$ is a product of the arrangements of the individual
components, the flat $L$ also decomposes componentwise.

First consider the part of the flat $L$ corresponding to a walk
component $\mathsf W_{w_a}$. It is determined by a zero block of
coordinates and by $r_a$ nonzero blocks within which the coordinates
have equal absolute values up to sign. The dimension of this part of
the flat is $r_a$, and the arrangement induced on it is linearly
isomorphic to the arrangement of type $B_{r_a}$.

For a bridge component $\mathsf B_{b_j}$, the flat is determined by a
partition of the coordinates into $\ell_j$ nonempty blocks of equal
values. The corresponding part of the flat has dimension $\ell_j-1$,
and the arrangement induced on it is of type $A_{\ell_j-1}$.

Consequently,

$$
\dim L
=
\sum_{a=1}^{s}r_a
+
\sum_{j=1}^{r}(\ell_j-1),
$$
and the entire arrangement induced on $L$ is linearly isomorphic to the
product
\begin{equation}
\label{eq:induced-arrangement-product}
\prod_{a=1}^{s}\cB_{r_a}
\times
\prod_{j=1}^{r}\cA_{\ell_j-1}.
\end{equation}

The characteristic polynomials of the arrangements of types
$B_p$ and $A_{\ell-1}$ are well known; see, for example,
\cite{Stanley,KVZ2017weyl}. They are given by
\begin{equation}
\label{eq:coxeter-characteristic-polynomials}
\chi_{\cB_p}(t)
=
\prod_{k=1}^{p}\bigl(t-(2k-1)\bigr),
\qquad
\chi_{\cA_{\ell-1}}(t)
=
\prod_{k=1}^{\ell-1}(t-k).
\end{equation}

The characteristic polynomial of a product of arrangements is the
product of their characteristic polynomials. Therefore, the
characteristic polynomial of the arrangement induced on $L$ is

$$
\chi_L(t)
=
\prod_{a=1}^{s}
\prod_{k=1}^{r_a}\bigl(t-(2k-1)\bigr)
\prod_{j=1}^{r}
\prod_{k=1}^{\ell_j-1}(t-k).
$$

Lemma~\ref{lem:zaslavsky-generic-section} uses the absolute values of
the coefficients of the characteristic polynomial. To record them,
introduce the polynomials

$$
P_p^{\mathrm B}(t)
:=
\prod_{k=1}^{p}(t+2k-1),
\qquad
P_0^{\mathrm B}(t):=1,
$$
and

$$
P_\ell^{\mathrm A}(t)
:=
\prod_{k=1}^{\ell-1}(t+k),
\qquad
P_1^{\mathrm A}(t):=1.
$$

Put
\begin{equation}
\label{eq:flat-characteristic-polynomial}
P_L(t)
:=
\prod_{a=1}^{s}P_{r_a}^{\mathrm B}(t)
\prod_{j=1}^{r}P_{\ell_j}^{\mathrm A}(t).
\end{equation}
If

$$
\chi_L(t)
=
\sum_{k=0}^{\dim L}
(-1)^{\dim L-k}a_k(L)t^k,
$$
then

$$
P_L(t)
=
(-1)^{\dim L}\chi_L(-t)
=
\sum_{k=0}^{\dim L}a_k(L)t^k.
$$
In other words, the coefficient $[t^k]P_L(t)$ is equal to the number
$a_k(L)$ appearing in formula~\eqref{eq:zaslavsky-generic-section}.

It follows from Lemma~\ref{lem:general-position-for-arrangement} that
$W$ is in general position with respect to $\cA_\tau$. Then $W\cap L$
is in general position with respect to the arrangement induced on $L$.
If $\dim L>d$, the subspace $W\cap L$ has codimension $d$ in $L$, and
Lemma~\ref{lem:zaslavsky-generic-section} gives
\begin{equation}
\label{eq:RdL}
R_{\tau,d}(L)
=
2\sum_{i\ge0}
[t^{\,d+1+2i}]P_L(t).
\end{equation}

If $\dim L\le d$, then $W\cap L=\{0\}$ and does not intersect any
relatively open chamber of the arrangement induced on $L$. In this
case, $R_{\tau,d}(L)=0$, which is also consistent with
\eqref{eq:RdL}, since the degree of $P_L$ is $\dim L$.

Substituting \eqref{eq:RdL} into
\eqref{eq:general-flat-formula}, we obtain
\begin{equation}
\label{eq:flat-sum-before-factorization}
\cZ_{\tau,d}(u;\xi)
=
2\sum_{i\ge0}[t^{\,d+1+2i}]
\left(
\frac1{|G_\tau|}
\sum_{L\in\mathcal L(\cA_\tau)}
(-1)^{M-\dim L}
\Omega(L,u)P_L(t)
\right).
\end{equation}

All quantities in the inner sum are determined solely by the
arrangement $\cA_\tau$ and do not depend on the particular collection
of increments $\xi$. Formula
\eqref{eq:flat-sum-before-factorization} already proves that
$\cZ_{\tau,d}(u;\xi)$ depends only on the type $\tau$ and the
dimension $d$.

In the next section, we explicitly compute the inner sum in
\eqref{eq:flat-sum-before-factorization}.

\section{A Closed Form for the Generating Function}

\subsection{Reduction to the Enumeration of Smirnov Words}

For a component $\mathsf W_w$ and $0\le p\le w$, denote by
\begin{equation}
\label{eq:Psi-B}
\Psi^{\mathrm B}_{w,p}(u)
:=
\sum_{\substack{
c\in\{-p,\dots,p\}^w\\
\{1,\dots,p\}\subseteq\{|c_1|,\dots,|c_w|\}\\
c\mathbin{\cdot}0\text{ is a Smirnov word}
}}
u^{\des(c\mathbin{\cdot}0)}
\end{equation}
the descent-generating polynomial for the Smirnov words encoding the
$p$-dimensional faces of the arrangement $\cB_w$.

The condition
$\{1,\dots,p\}\subseteq\{|c_1|,\dots,|c_w|\}$
means that every nonzero absolute level occurs in the word. Thus, the
word indeed encodes a face of dimension $p$, rather than a face of
smaller dimension.

Similarly, for a component $\mathsf B_b$ and
$1\le\ell\le b+1$, put
\begin{equation}
\label{eq:Psi-A}
\Psi^{\mathrm A}_{b,\ell}(u)
:=
\sum_{\substack{
c\in[\ell]^{b+1}\\
c\text{ is surjective}\\
c\text{ is a Smirnov word}
}}
u^{\des(c)}.
\end{equation}

If the set of all possible multiplicity vectors of the words appearing
in the definition of $\Psi^{\mathrm B}_{w,p}(u)$ is denoted by

$$
\Gamma^{\mathrm B}_{w,p}
:=
\left\{
(\gamma_0;\gamma_1,\dots,\gamma_p):
\gamma_0\ge0,\ \gamma_1,\dots,\gamma_p\ge1,\
\sum_{a=0}^{p}\gamma_a=w
\right\},
$$
then it follows directly from the definitions that

$$
\Psi^{\mathrm B}_{w,p}(u)
=
\sum_{\gamma\in\Gamma^{\mathrm B}_{w,p}}
\omega_{\mathrm B}(\gamma,u).
$$

Similarly, if

$$
\Gamma^{\mathrm A}_{b,\ell}
:=
\left\{
(\gamma_1,\dots,\gamma_\ell):
\gamma_1,\dots,\gamma_\ell\ge1,\
\sum_{a=1}^{\ell}\gamma_a=b+1
\right\},
$$
then

$$
\Psi^{\mathrm A}_{b,\ell}(u)
=
\sum_{\gamma\in\Gamma^{\mathrm A}_{b,\ell}}
\omega_{\mathrm A}(\gamma,u).
$$

Define the polynomials $K_w(t,u)$ and $L_b(t,u)$ by
\begin{equation}
\label{eq:walk-component-polynomial}
K_w(t,u)
:=
\sum_{p=0}^{w}
(-1)^{w-p}
\frac{\Psi^{\mathrm B}_{w,p}(u)}{2^pp!}
P_p^{\mathrm B}(t)
\end{equation}
and
\begin{equation}
\label{eq:bridge-component-polynomial}
L_b(t,u)
:=
\sum_{\ell=1}^{b+1}
(-1)^{b+1-\ell}
\frac{\Psi^{\mathrm A}_{b,\ell}(u)}{\ell!}
P_\ell^{\mathrm A}(t).
\end{equation}

In Sections~7.2 and~7.3, we show that the generating functions of these
polynomials have the forms \eqref{eq:walk-component-gf} and
\eqref{eq:bridge-component-gf}. It is precisely the polynomials
$K_w(t,u)$ and $L_b(t,u)$ that appear in the statement of
Theorem~\ref{thm:general-level-polynomial}.

\begin{proposition}
\label{prop:general-deterministic-formula}
Let $\xi$ be a collection of increments of type $\tau$ in general linear
position. Then
\begin{equation}
\label{eq:deterministic-product-formula}
\cZ_{\tau,d}(u;\xi)
=
2\sum_{i\ge0}
[t^{\,d+1+2i}]
\prod_{a=1}^{s}K_{w_a}(t,u)
\prod_{j=1}^{r}L_{b_j}(t,u).
\end{equation}
\end{proposition}

\begin{proof}
By formula~\eqref{eq:flat-sum-before-factorization}, it is enough to
compute the inner sum

$$
\frac1{|G_\tau|}
\sum_{L\in\mathcal L(\cA_\tau)}
(-1)^{M-\dim L}\Omega(L,u)P_L(t).
$$

First consider a single component of type $\mathsf W_w$ and fix
$p\in\{0,\dots,w\}$. Every $p$-dimensional flat
$L\in\mathcal L(\cB_w)$ contains exactly $2^pp!$ faces $F$ satisfying
$\Span F=L$, since these faces are the chambers of the arrangement of
type $B_p$ induced on $L$. By
Corollary~\ref{cor:omega-depends-on-flat}, each of them satisfies
$\Omega(F,u)=\Omega(L,u)$. Therefore,
\begin{equation}
\label{eq:B-flat-face-count}
2^pp!
\sum_{\substack{L\in\mathcal L(\cB_w)\\ \dim L=p}}
\Omega(L,u)
=
\sum_{\substack{F\text{ is a face of }\cB_w\\ \dim F=p}}
\Omega(F,u).
\end{equation}

By Proposition~\ref{prop:face-orbits}, the $p$-dimensional faces of the
arrangement $\cB_w$ decompose into orbits indexed by the multiplicity
vectors
$\gamma\in\Gamma^{\mathrm B}_{w,p}$.
For the orbit corresponding to $\gamma$, Proposition
\ref{prop:face-weight-factorization}, together with the fact that the
order of the group is the product of the order of the stabilizer and
the size of the orbit, gives

$$
\sum_{F:\,\gamma(F)=\gamma}\Omega(F,u)
=
|B_w|\omega_{\mathrm B}(\gamma,u).
$$

Summing this equality over all
$\gamma\in\Gamma^{\mathrm B}_{w,p}$, we obtain

$$
\sum_{\substack{F\text{ is a face of }\cB_w\\ \dim F=p}}
\Omega(F,u)
=
|B_w|
\sum_{\gamma\in\Gamma^{\mathrm B}_{w,p}}
\omega_{\mathrm B}(\gamma,u)
=
|B_w|\Psi^{\mathrm B}_{w,p}(u).
$$

Together with~\eqref{eq:B-flat-face-count}, this gives
\begin{equation}
\label{eq:B-flat-sum}
\frac1{|B_w|}
\sum_{\substack{L\in\mathcal L(\cB_w)\\ \dim L=p}}
\Omega(L,u)
=
\frac{\Psi^{\mathrm B}_{w,p}(u)}{2^pp!}.
\end{equation}

The argument for a component of type $\mathsf B_b$ is analogous.
Fix $\ell\in\{1,\dots,b+1\}$. Every flat
$L\in\mathcal L(\cA_b)$ of dimension $\ell-1$ contains exactly
$\ell!$ faces with linear span $L$. These faces decompose into orbits
indexed by the multiplicity vectors
$\gamma\in\Gamma^{\mathrm A}_{b,\ell}$. Applying Propositions
\ref{prop:face-orbits} and
\ref{prop:face-weight-factorization}, we obtain

$$
\sum_{\substack{F\text{ is a face of }\cA_b\\
                \dim F=\ell-1}}
\Omega(F,u)
=
|S_{b+1}|
\sum_{\gamma\in\Gamma^{\mathrm A}_{b,\ell}}
\omega_{\mathrm A}(\gamma,u)
=
|S_{b+1}|\Psi^{\mathrm A}_{b,\ell}(u).
$$

Consequently,
\begin{equation}
\label{eq:A-flat-sum}
\frac1{|S_{b+1}|}
\sum_{\substack{L\in\mathcal L(\cA_b)\\
                \dim L=\ell-1}}
\Omega(L,u)
=
\frac{\Psi^{\mathrm A}_{b,\ell}(u)}{\ell!}.
\end{equation}

We now return to the arrangement $\cA_\tau$. Every flat
$L\in\mathcal L(\cA_\tau)$ has a unique representation as a product of
flats of the individual components. Suppose that the parts corresponding
to the walks have dimensions $p_1,\dots,p_s$, while the parts
corresponding to the bridges have dimensions
$\ell_1-1,\dots,\ell_r-1$. Then

$$
\dim L
=
\sum_{a=1}^{s}p_a+
\sum_{j=1}^{r}(\ell_j-1)
$$
and

$$
P_L(t)
=
\prod_{a=1}^{s}P_{p_a}^{\mathrm B}(t)
\prod_{j=1}^{r}P_{\ell_j}^{\mathrm A}(t).
$$

By Proposition~\ref{prop:face-weight-factorization}, the quantity
$\Omega(L,u)$ also factors into a product of expressions corresponding
to the individual components. Moreover,

$$
(-1)^{M-\dim L}
=
\prod_{a=1}^{s}(-1)^{w_a-p_a}
\prod_{j=1}^{r}(-1)^{b_j+1-\ell_j}.
$$

By \eqref{eq:B-flat-sum} and \eqref{eq:A-flat-sum}, the sum over all
flats factorizes:

$$
\begin{aligned}
&\frac1{|G_\tau|}
\sum_{L\in\mathcal L(\cA_\tau)}
(-1)^{M-\dim L}\Omega(L,u)P_L(t)\\
&\quad=
\prod_{a=1}^{s}
\left(
\sum_{p=0}^{w_a}
(-1)^{w_a-p}
\frac{\Psi^{\mathrm B}_{w_a,p}(u)}{2^pp!}
P_p^{\mathrm B}(t)
\right)\\
&\qquad\quad\times
\prod_{j=1}^{r}
\left(
\sum_{\ell=1}^{b_j+1}
(-1)^{b_j+1-\ell}
\frac{\Psi^{\mathrm A}_{b_j,\ell}(u)}{\ell!}
P_\ell^{\mathrm A}(t)
\right).
\end{aligned}
$$

By definitions~\eqref{eq:walk-component-polynomial} and
\eqref{eq:bridge-component-polynomial}, the right-hand side is equal to

$$
\prod_{a=1}^{s}K_{w_a}(t,u)
\prod_{j=1}^{r}L_{b_j}(t,u).
$$

Substituting this equality into
\eqref{eq:flat-sum-before-factorization}, we obtain

$$
\cZ_{\tau,d}(u;\xi)
=
2\sum_{i\ge0}
[t^{\,d+1+2i}]
\prod_{a=1}^{s}K_{w_a}(t,u)
\prod_{j=1}^{r}L_{b_j}(t,u),
$$
as required.
\end{proof}

Thus, in order to prove the main theorem, it remains only to show that
the generating functions of $K_w(t,u)$ and $L_b(t,u)$ have the forms

$$
\sum_{w\ge0}K_w(t,u)z^w
=
\frac{(1-u\rho)\rho^{(t-1)/2}}{\rho^t-u},
$$

$$
\sum_{b\ge0}L_b(t,u)z^{b+1}
=
\frac{1-\rho^t}{t(\rho^t-u)},
$$
where $\rho=\frac{1-z}{1-uz}$.

\subsection{The Generating Function for Walk Components}

We begin with the formula for $K_w(t,u)$. For an integer $j\ge0$,
consider the descent-generating polynomial of words of length $w$ over
the alphabet $\{-j,\dots,j\}$ that have no two equal adjacent letters
after appending the final letter $0$:

$$
\Phi^{\mathrm B}_{w,j}(u)
:=
\sum_{\substack{
c\in\{-j,\dots,j\}^w\\
c\mathbin{\cdot}0\text{ is a Smirnov word}
}}
u^{\des(c\mathbin{\cdot}0)}.
$$

Partition these words according to the number of distinct nonzero
absolute values that occur in them. If a word uses exactly $p$ such
values, then they can be chosen from $1,\dots,j$ in exactly
$\binom jp$ ways. Once the values have been chosen, the unique
order-preserving relabelling of them by the numbers $1,\dots,p$ maps
the word to one of the words counted by
$\Psi^{\mathrm B}_{w,p}(u)$. The number of descents is unchanged under
this relabelling. Consequently,
\begin{equation}
\label{eq:Phi-B-binomial-expansion}
\Phi^{\mathrm B}_{w,j}(u)
=
\sum_{p=0}^{w}
\binom jp\Psi^{\mathrm B}_{w,p}(u).
\end{equation}

For fixed $w$, the right-hand side of
\eqref{eq:Phi-B-binomial-expansion} is a polynomial in $j$ of degree
at most $w$. We use this formula as the polynomial continuation of
$\Phi^{\mathrm B}_{w,j}(u)$ to arbitrary values of the parameter $j$.

Put $\alpha=(t+1)/2$. From the identity

$$
\frac{P_p^{\mathrm B}(t)}{2^pp!}
=
\frac{(t+1)(t+3)\cdots(t+2p-1)}{2^pp!}
=
\binom{\alpha+p-1}{p}
=
(-1)^p\binom{-\alpha}{p}
$$
and definition \eqref{eq:walk-component-polynomial}, we obtain

$$
\begin{aligned}
K_w(t,u)
&=
\sum_{p=0}^{w}
(-1)^{w-p}
\Psi^{\mathrm B}_{w,p}(u)
\frac{P_p^{\mathrm B}(t)}{2^pp!}\\
&=
(-1)^w
\sum_{p=0}^{w}
\binom{-\alpha}{p}
\Psi^{\mathrm B}_{w,p}(u).
\end{aligned}
$$

Comparison with \eqref{eq:Phi-B-binomial-expansion} gives
\begin{equation}
\label{eq:K-via-Phi-B}
K_w(t,u)
=
(-1)^w
\Phi^{\mathrm B}_{w,-(t+1)/2}(u).
\end{equation}

It remains to compute the generating function of the polynomials
$\Phi^{\mathrm B}_{w,j}(u)$ for integers $j\ge0$.

Fix the alphabet $\{-j,\dots,j\}$. For each of its letters $c$, denote
by $A_c$ the generating function of nonempty Smirnov words ending in
the letter $c$:

$$
A_c(z,u)
:=
\sum_{m\ge1}
\ \sum_{\substack{
a_1\cdots a_m\text{ is a Smirnov word}\\
a_i\in\{-j,\dots,j\},\ a_m=c
}}
u^{\des(a_1\cdots a_m)}z^m.
$$

The variable $z$ records the length of the word, while the variable $u$
records the number of descents.

In the unsigned case of the alphabet $\{1,\dots,j\}$, the generating
function of Smirnov words is a specialization of the symmetric function
considered in~\cite[Theorem~7.2]{ShareshianWachs}. Below, we modify
their method for the alphabet $\{-j,\dots,j\}$ and a fixed final letter
$0$.

The one-letter word $c$ contributes the term $z$. If the letter
preceding the final letter $c$ is $a<c$, no new descent is created; if
$a>c$, the number of descents increases by one. The case $a=c$ is
excluded by the Smirnov condition. Thus, for every
$c\in\{-j,\dots,j\}$, we have
\begin{equation}
\label{eq:A-c-transfer}
A_c
=
z\left(
1+\sum_{a<c}A_a
+u\sum_{a>c}A_a
\right).
\end{equation}

Compare the equations for two adjacent letters $c$ and $c+1$. They can
be written as

$$
\begin{aligned}
A_c
&=
z\left(
1+\sum_{a<c}A_a
+uA_{c+1}
+u\sum_{a>c+1}A_a
\right),\\
A_{c+1}
&=
z\left(
1+\sum_{a<c}A_a
+A_c
+u\sum_{a>c+1}A_a
\right).
\end{aligned}
$$

Subtracting the first equality from the second, we obtain

$$
A_{c+1}-A_c=zA_c-uzA_{c+1},
$$
\begin{equation}
\label{eq:A-c-ratio}
A_{c+1}(1+uz)=A_c(1+z).
\end{equation}

Introduce the notation

$$
p=\frac{1+z}{1+uz}.
$$

It follows from \eqref{eq:A-c-ratio} that
\begin{equation}
\label{eq:A-c-geometric}
A_c=A_{-j}p^{c+j},
\qquad -j\le c\le j.
\end{equation}

Substitute \eqref{eq:A-c-geometric} into
\eqref{eq:A-c-transfer} for $c=-j$. Since there are no letters smaller
than $-j$, we obtain

$$
A_{-j}
=
z\left(
1+u\sum_{a=-j+1}^{j}A_a
\right)
=
z\left(
1+uA_{-j}\sum_{\ell=1}^{2j}p^\ell
\right).
$$

Consequently,

$$
\frac{A_{-j}}{z}
=
\frac{1}
{1-uz\sum_{\ell=1}^{2j}p^\ell}.
$$

Using the sum of a geometric progression and the identity
$1-p=-z(1-up)$, we transform the denominator:

$$
1-uz\sum_{\ell=1}^{2j}p^\ell
=
\frac{1-up^{2j+1}}{1-up}.
$$

Thus,
\begin{equation}
\label{eq:A-minus-j}
\frac{A_{-j}}{z}
=
\frac{1-up}{1-up^{2j+1}}.
\end{equation}

Appending the final letter $0$ establishes a bijection between the
words counted by $\Phi^{\mathrm B}_{w,j}(u)$ and Smirnov words of
length $w+1$ over the alphabet $\{-j,\dots,j\}$ that end in the letter
$0$. This bijection preserves the number of descents. Since the variable
$z$ in $A_0$ also records the appended letter, we have

$$
\sum_{w\ge0}\Phi^{\mathrm B}_{w,j}(u)z^w=\frac{A_0}{z}.
$$

It follows from \eqref{eq:A-c-geometric} and
\eqref{eq:A-minus-j} that
\begin{equation}
\label{eq:Phi-B-generating-function}
\sum_{w\ge0}\Phi^{\mathrm B}_{w,j}(u)z^w
=
p^j\frac{1-up}{1-up^{2j+1}},
\qquad
p=\frac{1+z}{1+uz}.
\end{equation}

Thus, identity \eqref{eq:Phi-B-generating-function} has been obtained for
integers $j\ge0$. For fixed $w$, its coefficient of $z^w$ coincides
with the polynomial in \eqref{eq:Phi-B-binomial-expansion}, and hence
the identity allows the substitution of an arbitrary value of $j$ by
means of the specified polynomial continuation.

According to \eqref{eq:K-via-Phi-B},

$$
\sum_{w\ge0}K_w(t,u)z^w
=
\sum_{w\ge0}
\Phi^{\mathrm B}_{w,-(t+1)/2}(u)(-z)^w.
$$

In formula \eqref{eq:Phi-B-generating-function}, replace $z$ by $-z$,
put $j=-(t+1)/2$, and introduce the notation

$$
\rho=\frac{1-z}{1-uz}.
$$

Then

$$
\begin{aligned}
\sum_{w\ge0}K_w(t,u)z^w
&=
\rho^{-(t+1)/2}
\frac{1-u\rho}{1-u\rho^{-t}}\\
&=
\frac{(1-u\rho)\rho^{(t-1)/2}}
{\rho^t-u}.
\end{aligned}
$$

We have obtained the required generating function

$$
\sum_{w\ge0}K_w(t,u)z^w
=
\frac{(1-u\rho)\rho^{(t-1)/2}}{\rho^t-u},
\qquad
\rho=\frac{1-z}{1-uz}.
$$

All powers with formal exponents are understood through the generalized
binomial expansion; for every fixed $w$, the coefficient of $z^w$ is a
polynomial in $t$ and $u$.

\subsection{The Generating Function for Bridge Components}

For integers $m,j\ge0$, put

$$
\Phi^{\mathrm A}_{m,j}(u)
:=
\sum_{\substack{
c\in[j]^m\\
c\text{ is a Smirnov word}
}}
u^{\des(c)}.
$$
Here we set $\Phi^{\mathrm A}_{0,j}(u)=1$ and
$\Phi^{\mathrm A}_{m,0}(u)=0$ for $m\ge1$.

The polynomial $\Phi^{\mathrm A}_{m,j}(u)$ is a specialization of the
generating function for Smirnov words from
\cite[Theorem~7.2]{ShareshianWachs}; for completeness, we give its
direct derivation below.

As in the case of walk components, partition the words according to the
number of distinct letters used and relabel the selected letters while
preserving their order. We obtain
\begin{equation}
\label{eq:Phi-A-binomial-expansion}
\Phi^{\mathrm A}_{m,j}(u)
=
\sum_{\ell=1}^{m}
\binom j\ell
\Psi^{\mathrm A}_{m-1,\ell}(u),
\qquad m\ge1.
\end{equation}
For fixed $m$, we regard the right-hand side as the polynomial
continuation of $\Phi^{\mathrm A}_{m,j}(u)$ to arbitrary values of $j$.

From the identity

$$
\frac{P_\ell^{\mathrm A}(t)}{\ell!}
=
\frac{(t+1)\cdots(t+\ell-1)}{\ell!}
=
\frac{(-1)^\ell}{t}\binom{-t}{\ell}
$$
and definition~\eqref{eq:bridge-component-polynomial}, it follows that
\begin{equation}
\label{eq:L-via-Phi-A}
L_b(t,u)
=
\frac{(-1)^{b+1}}{t}
\Phi^{\mathrm A}_{b+1,-t}(u).
\end{equation}
The right-hand side is a polynomial in $t$, since
$\Phi^{\mathrm A}_{b+1,j}(u)$ vanishes at $j=0$.

It remains to compute the generating function of the polynomials
$\Phi^{\mathrm A}_{m,j}(u)$.
For each letter $c\in[j]$, again define the generating function of
nonempty Smirnov words over the alphabet $[j]$ ending in the letter $c$:

$$
A_c(z,u)
:=
\sum_{m\ge1}
\ \sum_{\substack{
(a_1,\dots,a_m)\in[j]^m\\
a_k\neq a_{k+1},\ 1\le k<m\\
a_m=c
}}
u^{\des(a_1\cdots a_m)}z^m.
$$

As in the preceding subsection, appending the final letter gives

$$
A_c
=
z\left(
1+\sum_{a<c}A_a
+u\sum_{a>c}A_a
\right).
$$
Consequently,

$$
A_{c+1}(1+uz)=A_c(1+z).
$$
For $p=(1+z)/(1+uz)$, we have $A_c=A_1p^{c-1}$.

Here the first difference from the walk case arises. There, a fixed
final letter $0$ was appended to the word, and the required generating
function was expressed in terms of $A_0$. For a bridge, the final letter
is not fixed, and therefore we must sum over all possible final letters:

$$
\sum_{m\ge0}\Phi^{\mathrm A}_{m,j}(u)z^m
=
1+\sum_{c=1}^{j}A_c.
$$
Substituting $A_c=A_1p^{c-1}$ and performing the same geometric-series
calculation as in the preceding subsection gives
\begin{equation}
\label{eq:Phi-A-generating-function}
\sum_{m\ge0}\Phi^{\mathrm A}_{m,j}(u)z^m
=
\frac{(1-u)p^j}{1-up^j},
\qquad
p=\frac{1+z}{1+uz}.
\end{equation}

We now pass to the polynomials $L_b(t,u)$. By
\eqref{eq:L-via-Phi-A}, we obtain

$$
\begin{aligned}
\sum_{b\ge0}L_b(t,u)z^{b+1}
&=
\frac1t
\sum_{m\ge1}
(-1)^m\Phi^{\mathrm A}_{m,-t}(u)z^m\\
&=
\frac1t
\left(
\sum_{m\ge0}
\Phi^{\mathrm A}_{m,-t}(u)(-z)^m-1
\right).
\end{aligned}
$$

In \eqref{eq:Phi-A-generating-function}, replace $z$ by $-z$, set
$j=-t$, and write
$
\rho=\frac{1-z}{1-uz}.
$
Then

$$
\sum_{m\ge0}
\Phi^{\mathrm A}_{m,-t}(u)(-z)^m
=
\frac{1-u}{\rho^t-u}.
$$
Hence

$$
\sum_{b\ge0}L_b(t,u)z^{b+1}
=
\frac1t
\left(
\frac{1-u}{\rho^t-u}-1
\right)
=
\frac{1-\rho^t}{t(\rho^t-u)},
$$
as required.
As always, the identity is understood as an identity of formal power
series in $z$, and the apparent singularity at $t=0$ is removable.

\section{Radon Partitions}

We now turn to the generating function for the expected numbers of Radon partitions. Let
$
S_i=X_1+\cdots+X_i
$
be the points of a random walk with exchangeable increments in
$\R^d$. Translating all points by the same vector does not change the
Radon partitions, and therefore we translate the configuration by
$-S_1$. Put $m=n-1$,

$$
P_0:=0,\qquad
P_k:=S_{k+1}-S_1=x_1+\cdots+x_k,\qquad
x_k:=X_{k+1},\quad 1\le k\le m.
$$
Then $R_q(S)=R_q(P)$, and the increments $x_1,\dots,x_m$ remain
exchangeable, since it is enough to consider permutations of the
original increments that fix $X_1$.

Consider the homogenized configuration
$
\widehat P_k=(P_k,1)\in\R^{d+1}
$
and the linear map

$$
\widehat P:\R^n\longrightarrow\R^{d+1},
\qquad
\widehat P\lambda=\sum_{k=0}^{m}\lambda_k\widehat P_k.
$$
The space $\Ker\widehat P$ is the space of affine dependencies of the
points $P_0,\dots,P_m$, that is, their linear Gale dual space; basic
facts about Gale duality can be found in
\cite[Section~5.6]{Matousek}. The one-dimensional case of this
construction and the corresponding representation of the coefficients
by cyclic differences were described in
\cite[Lemma~4.2]{Barysheva}.

As before, put
$
E:=\R^n/\R\mathbf 1,
$
where
$
\mathbf 1=(1,\dots,1),
$
and index the coordinates of representatives of elements of $E$ by
$0,1,\dots,m$. Define a linear isomorphism
$
A_{\mathrm{aff}}^{-1}:E\longrightarrow\mathbf 1^\perp\subset\R^n
$
by
\begin{equation}
\label{eq:affine-cyclic-differences}
A_{\mathrm{aff}}^{-1}(h)
=
(h_0-h_1,\ h_1-h_2,\dots,h_{m-1}-h_m,\ h_m-h_0).
\end{equation}
This formula is well defined on the quotient space, since adding the
same constant to all coordinates $h_i$ does not change their
differences.
Using the increments $x_1,\dots,x_m$, define the linear map

$$
X_{\mathrm{aff}}:E\longrightarrow\R^d,
\qquad
X_{\mathrm{aff}}(h)
:=
\sum_{j=1}^{m}(h_j-h_0)x_j.
$$
If
$\lambda=A_{\mathrm{aff}}^{-1}(h)$, then
$\sum_{k=0}^{m}\lambda_k=0$, and summation by parts gives

$$
\sum_{k=0}^{m}\lambda_kP_k
=
\sum_{j=1}^{m}(h_j-h_0)x_j
=
X_{\mathrm{aff}}(h).
$$
Consequently,
\begin{equation}
\label{eq:affine-gale-kernel}
\Ker\widehat P
=
A_{\mathrm{aff}}^{-1}\Ker X_{\mathrm{aff}}.
\end{equation}
In particular, choosing the unique representative of the class $[h]$
with $h_0=0$, we obtain the familiar representation

$$
\lambda_0=-h_1,\qquad
\lambda_k=h_k-h_{k+1}\quad(1\le k<m),
\qquad
\lambda_m=h_m.
$$
Thus, the Gale dual vectors are the cyclic successive differences of
the coordinates $h_0,h_1,\dots,h_m$, where $h_0$ follows again after
$h_m$.

For $I\subseteq\{0,\dots,m\}$, define the open cone

$$
D_I
:=
\left\{
[h]\in E:
\begin{array}{ll}
h_k-h_{k+1}>0,& k\in I,\\
h_k-h_{k+1}<0,& k\notin I,
\end{array}
\right\},
\qquad h_{m+1}:=h_0.
$$
As before, denote $W:=\Ker X_{\mathrm{aff}}$. It follows from the
arguments above that
\begin{equation}
\label{eq:affine-radon-descent-cone}
\Ker\widehat P\cap O_I\neq\varnothing
\quad\Longleftrightarrow\quad
W\cap D_I\neq\varnothing.
\end{equation}
On the other hand, by the properties of Gale duality, Radon partitions
of the points correspond to linear partitions of the dual points
(see~\cite[Corollary~5.6.3]{Matousek}), that is,

$$
\conv(P_I)\cap\conv(P_{I^c})\neq\varnothing
\quad\Longleftrightarrow\quad
\Ker\widehat P\cap O_I\neq\varnothing.
$$
Therefore,
\begin{equation}
\label{eq:Rq-via-cyclic-cones}
R_q(P)
=
\#\left\{
I\subseteq\{0,\dots,m\}:
|I|=q,\quad
W\cap D_I\neq\varnothing
\right\}.
\end{equation}
For $I=\varnothing$ and $I=\{0,\dots,m\}$, the cones $D_I$ are empty,
since the sum of all cyclic differences is zero; this is consistent
with the equalities $R_0(P)=R_n(P)=0$.

As in the case of conic partitions, for a fixed collection of increments
$x=(x_1,\dots,x_m)$, define the polynomial
\begin{equation}
\label{eq:affine-orbit-polynomial}
\mathcal R_{n,d}(u;x)
:=
\frac1{m!}
\sum_{\pi\in S_m}
\sum_{q=0}^{n}R_q\bigl(P(\pi x)\bigr)u^q,
\qquad m=n-1,
\end{equation}
where $P(\pi x)$ denotes the configuration of partial sums of the
permuted increments. Since $x_1,\dots,x_m$ are exchangeable, averaging
with respect to their joint distribution can be replaced by averaging
over the orbit:
\begin{equation}
\label{eq:affine-probability-orbit-average}
\E\sum_{q=0}^{n}R_q(P)u^q
=
\E\,\mathcal R_{n,d}(u;x).
\end{equation}

The group $S_m$ is naturally embedded into $S_n$ as the stabilizer of
the coordinate $0$ in the space $E=\R^n/\R\mathbf 1$. If
$\pi\in S_m$ and $\widetilde\pi\in S_n$ denotes its extension fixing
$0$, then \eqref{eq:affine-gale-kernel} and
\eqref{eq:affine-radon-descent-cone} imply
\begin{equation}
\label{eq:affine-orbit-via-cones}
\mathcal R_{n,d}(u;x)
=
\frac1{m!}
\sum_{\pi\in S_m}
\sum_{I\subseteq\{0,\dots,m\}}
u^{|I|}
\mathbf 1_{\{W\cap\widetilde\pi D_I\neq\varnothing\}}.
\end{equation}

Let $c=(0\,1\,\dots\,m)\in S_n$ be the cyclic permutation of the
coordinates. It follows from the definition of the cones $D_I$ through
cyclic differences that

$$
c^rD_I=D_{c^rI},
\qquad 0\le r<n.
$$
Therefore, for every $\widetilde\pi\in S_m$ and every $r$, the sum over
all $I$ remains unchanged if $\widetilde\pi D_I$ is replaced by
$\widetilde\pi c^rD_I$: it is enough to relabel the subset $I$ as
$c^rI$. On the other hand, every element $\sigma\in S_n$ has a unique
representation of the form

$$
\sigma=\widetilde\pi c^r,
\qquad
\pi\in S_m,\quad 0\le r<n.
$$
Consequently, \eqref{eq:affine-orbit-via-cones} can be rewritten as the
full average over the group $S_n$:
\begin{equation}
\label{eq:affine-full-symmetric-average}
\mathcal R_{n,d}(u;x)
=
\frac1{n!}
\sum_{\sigma\in S_n}
\sum_{I\subseteq\{0,\dots,m\}}
u^{|I|}
\mathbf 1_{\{W\cap\sigma D_I\neq\varnothing\}}.
\end{equation}

The remainder of the proof repeats almost verbatim the proof of the
theorem on conic partitions. The only difference is that the cones
$D_I$ are defined by the signs of the cyclic differences
$
h_k-h_{k+1},
$
where $h_{m+1}=h_0$, and therefore cyclic Smirnov words arise instead
of ordinary Smirnov words.

In the space $E=\R^n/\R\mathbf 1$, consider the Coxeter arrangement of
type $A_{n-1}$ defined by the hyperplanes
$
h_i=h_j
$
for $0\le i<j\le m$. Every cone $D_I$ is a union of relatively open
faces of its fan.
A relatively open face of the arrangement $A_{n-1}$ of dimension
$r-1$ is encoded by a surjective word
$
c=(c_0,\dots,c_m)\in[r]^n.
$
It is contained in some cone $D_I$ if and only if

$$
c_k\neq c_{k+1}\qquad(k\!\!\!\pmod n),
$$
that is, adjacent letters of the word are distinct also when passing
from the last letter to the first. In this case, the corresponding set
$I$ consists of the cyclic descents of the word:

$$
I=\{k:c_k>c_{k+1}\},
\qquad
|I|=\operatorname{cdes}(c).
$$
For $1\le r\le n$, put
\begin{equation}
\label{eq:cyclic-smirnov-polynomial}
\Psi^{\mathrm{cyc}}_{n,r}(u)
:=
\sum_{\substack{
c\in[r]^n\text{ surjective}\\
c_k\neq c_{k+1}\ (k\!\!\!\pmod n)
}}
u^{\operatorname{cdes}(c)}.
\end{equation}
The cyclic analogues of Lemma~\ref{lem:general-level-symmetry} and
Corollary~\ref{cor:omega-depends-on-flat} are proved by the same
involution on maximal alternating subwords in two adjacent letters.
As in the problem of linear partitions, after decomposing the cones
$D_I$ into faces of the arrangement, grouping them by flats, and
applying Lemma~\ref{lem:zaslavsky-generic-section}, we obtain
\begin{equation}
\label{eq:affine-radon-via-cyclic-smirnov}
\E\sum_{q=0}^{n}R_q(S)u^q
=
2\sum_{i\ge0}
[t^{\,d+1+2i}]\,C_{n-1}(t,u),
\end{equation}
where
\begin{equation}
\label{eq:cyclic-component-polynomial}
C_{n-1}(t,u)
:=
\sum_{r=1}^{n}
(-1)^{n-r}
\frac{\Psi^{\mathrm{cyc}}_{n,r}(u)}{r!}
\prod_{j=1}^{r-1}(t+j).
\end{equation}

Thus, the problem of the expected numbers of Radon partitions reduces
to the generating function for surjective cyclic Smirnov words with
respect to the number of cyclic descents.

\paragraph{Generating function for cyclic Smirnov words.}

It remains to compute the polynomials
$\Psi^{\mathrm{cyc}}_{n,r}(u)$ defined in
\eqref{eq:cyclic-smirnov-polynomial}, and thereby to find a closed
generating function for $C_{n-1}(t,u)$.
For an integer $j\ge0$, put

$$
\Phi^{\mathrm{cyc}}_{n,j}(u)
:=
\sum_{\substack{
c=(c_0,\dots,c_{n-1})\in[j]^n\\
c_k\neq c_{k+1}\ (k\!\!\!\pmod n)
}}
u^{\operatorname{cdes}(c)}.
$$
Unlike $\Psi^{\mathrm{cyc}}_{n,r}(u)$, here the word is not required to
use every letter of the alphabet.
As before, partitioning the words being counted according to the number
of letters actually used gives
\begin{equation}
\label{eq:cyclic-Phi-Psi}
\Phi^{\mathrm{cyc}}_{n,j}(u)
=
\sum_{r=1}^{n}
\binom jr\Psi^{\mathrm{cyc}}_{n,r}(u).
\end{equation}
For fixed $n$, the right-hand side is a polynomial in $j$, and therefore
\eqref{eq:cyclic-Phi-Psi} defines a polynomial continuation of
$\Phi^{\mathrm{cyc}}_{n,j}(u)$ to arbitrary values of $j$.

From the identity

$$
\frac1{r!}\prod_{\ell=1}^{r-1}(t+\ell)
=
\frac{(-1)^r}{t}\binom{-t}{r}
$$
and the definition \eqref{eq:cyclic-component-polynomial}, it follows
that
\begin{align}
C_{n-1}(t,u)
&=
\sum_{r=1}^{n}
(-1)^{n-r}
\frac{\Psi^{\mathrm{cyc}}_{n,r}(u)}{r!}
\prod_{\ell=1}^{r-1}(t+\ell)
\nonumber\\
&=
\frac{(-1)^n}{t}
\sum_{r=1}^{n}
\binom{-t}{r}\Psi^{\mathrm{cyc}}_{n,r}(u)
=
\frac{(-1)^n}{t}
\Phi^{\mathrm{cyc}}_{n,-t}(u).
\label{eq:C-via-cyclic-Phi}
\end{align}

To compute the polynomials
$\Phi^{\mathrm{cyc}}_{n,j}(u)$, we use a result of Ellzey and
Wachs~\cite{EllzeyWachs}. They consider the generating function

$$
\widetilde W_n(\mathbf x,u)
:=
\sum_{\substack{
c=(c_0,\dots,c_{n-1})\\
c_k\neq c_{k+1}\ (k\!\!\!\pmod n)
}}
u^{\operatorname{cdes}(c)}
x_{c_0}\cdots x_{c_{n-1}},
$$
and prove the formula
\begin{equation}
\label{eq:ellzey-wachs-cyclic-smirnov}
\sum_{n\ge1}\widetilde W_n(\mathbf x,u)z^n
=
\frac{
\displaystyle
\sum_{r\ge2}r\,u[r-1]_u e_r(\mathbf x)z^r
}{
\displaystyle
1-\sum_{r\ge2}u[r-1]_u e_r(\mathbf x)z^r
},
\end{equation}
where
$
[r-1]_u=1+u+\cdots+u^{r-2}
$
and $e_r$ denotes the elementary symmetric function.
Substitute
$
x_1=\cdots=x_j=1,
\
x_{j+1}=x_{j+2}=\cdots=0.
$
Then the left-hand side of
\eqref{eq:ellzey-wachs-cyclic-smirnov} becomes
$
\sum_{n\ge1}\Phi^{\mathrm{cyc}}_{n,j}(u)z^n,
$
while
$
e_r(\mathbf x)
$
becomes
$
\binom jr.
$
Put

$$
D_j(z,u)
:=
1-\sum_{r\ge2}
u[r-1]_u\binom jr z^r.
$$
The numerator in
\eqref{eq:ellzey-wachs-cyclic-smirnov} is equal to
$
-z\frac{\partial}{\partial z}D_j(z,u),
$
and therefore

$$
\sum_{n\ge1}\Phi^{\mathrm{cyc}}_{n,j}(u)z^n
=
-z\frac{\partial}{\partial z}\log D_j(z,u).
$$
The binomial formula directly gives

$$
D_j(z,u)
=
\frac{(1+uz)^j-u(1+z)^j}{1-u}.
$$
Thus,
\begin{equation}
\label{eq:cyclic-Phi-generating-function}
\sum_{n\ge1}\Phi^{\mathrm{cyc}}_{n,j}(u)z^n
=
-z\frac{\partial}{\partial z}
\log\left(
\frac{(1+uz)^j-u(1+z)^j}{1-u}
\right).
\end{equation}

We now use the polynomial continuation in the parameter $j$.
According to \eqref{eq:C-via-cyclic-Phi},

$$
\sum_{n\ge1}C_{n-1}(t,u)z^n
=
\frac1t
\sum_{n\ge1}
\Phi^{\mathrm{cyc}}_{n,-t}(u)(-z)^n.
$$
Substituting $j=-t$ into
\eqref{eq:cyclic-Phi-generating-function}
and replacing $z$ by $-z$, we obtain
\begin{equation}
\label{eq:cyclic-C-generating-function}
\sum_{n\ge0}C_n(t,u)z^{n+1}
=
-\frac{z}{t}\frac{\partial}{\partial z}
\log\left(
\frac{(1-uz)^{-t}-u(1-z)^{-t}}{1-u}
\right).
\end{equation}

The equality \eqref{eq:cyclic-C-generating-function} is understood as
an identity of formal power series in $z$. The apparent singularities
at $t=0$ and $u=1$ are removable, since every coefficient
$C_n(t,u)$ is given by the finite sum
\eqref{eq:cyclic-component-polynomial} and is a polynomial in $t$ and
$u$.

\section{Consequences of the Main Theorem}

\subsection{Absorption Probabilities}

The first consequence of the main theorem is the joint absorption
formula for systems of random walks and bridges, proved by Kabluchko,
Vysotsky and Zaporozhets in~\cite[Theorem~2.1]{KVZ2017faces}.
The cases of a single bridge and a single walk were obtained earlier by
the same authors in~\cite[Theorems~2.1 and~2.3]{KVZ2017weyl}.

\begin{corollary}[Kabluchko--Vysotsky--Zaporozhets absorption formula]
\label{cor:joint-absorption}

Let the joint distribution of the increments of a configuration of type

$$
\tau
=
(\mathsf W_{w_1},\dots,\mathsf W_{w_s},
 \mathsf B_{b_1},\dots,\mathsf B_{b_r})
$$
be invariant under the group $G_\tau$, and suppose that the
configuration
$T_\tau=(T_1,\dots,T_M)\subset\R^d$ is almost surely in general linear
position. Then
\begin{align}
&\Pp\left(
0\in\conv(T_1,\dots,T_M)
\right)=
\nonumber\\
&\quad=
\frac{2}{
\displaystyle
\prod_{a=1}^{s}2^{w_a}w_a!
\prod_{j=1}^{r}(b_j+1)!
}
\sum_{i\ge0}
[t^{\,d+1+2i}]
\prod_{a=1}^{s}
\prod_{k=1}^{w_a}(t+2k-1)
\prod_{j=1}^{r}
\prod_{k=1}^{b_j}(t+k).
\label{eq:joint-absorption}
\end{align}
\end{corollary}

\begin{proof}
Set $u=0$ in formula
\eqref{eq:main-general-formula}. On the left-hand side, only the term
with $q=0$ remains:

$$
\left.
\sum_{q=0}^{M}\E Z_q(T_\tau)u^q
\right|_{u=0}
=
\E Z_0(T_\tau).
$$
By the definition of the boundary quantity $Z_0$ and by general linear
position,

$$
Z_0(T_\tau)
=
\mathbf 1_{\{\pos(T_\tau)=\R^d\}}
=
\mathbf 1_{\{0\in\operatorname{int}\conv(T_\tau)\}}.
$$
Moreover, under general linear position, the events
$0\in\conv(T_\tau)$ and
$0\in\operatorname{int}\conv(T_\tau)$ coincide almost surely.
Consequently,

$$
\E Z_0(T_\tau)
=
\Pp\left(
0\in\conv(T_\tau)
\right)
=
\Pp\left(
0\in\operatorname{int}\conv(T_\tau)
\right).
$$

We now compute the right-hand side of the main formula at $u=0$. In
this case, $\rho=1-z$, and \eqref{eq:walk-component-gf} gives

$$
\sum_{w\ge0}K_w(t,0)z^w
=
(1-z)^{-(t+1)/2}.
$$
By the generalized binomial formula,

$$
K_w(t,0)
=
\frac{1}{2^w w!}
\prod_{k=1}^{w}(t+2k-1).
$$

Similarly, \eqref{eq:bridge-component-gf} gives

$$
\sum_{b\ge0}L_b(t,0)z^{b+1}
=
\frac{(1-z)^{-t}-1}{t},
$$
and hence

$$
L_b(t,0)
=
\frac{1}{(b+1)!}
\prod_{k=1}^{b}(t+k).
$$

Substituting these two equalities into
\eqref{eq:main-general-formula} at $u=0$, we obtain
\eqref{eq:joint-absorption}.
\end{proof}

For a single symmetrically exchangeable random walk with $n$ points,
Corollary~\ref{cor:joint-absorption} takes the form

$$
\Pp\left(
0\in\conv(S_1,\dots,S_n)
\right)
=
\frac{2}{2^n n!}
\sum_{i\ge0}
[t^{\,d+1+2i}]
(t+1)(t+3)\cdots(t+2n-1).
$$
This is the formula from~\cite[Theorem~2.3]{KVZ2017weyl}.

For an exchangeable bridge with $n+1$ increments and intermediate
points $R_1,\dots,R_n$, we obtain

$$
\Pp\left(
0\in\conv(R_1,\dots,R_n)
\right)
=
\frac{2}{(n+1)!}
\sum_{i\ge0}
[t^{\,d+1+2i}]
(t+1)(t+2)\cdots(t+n),
$$
which agrees with~\cite[Theorem~2.1]{KVZ2017weyl}.

\begin{remark}
Recall that the unsigned Stirling numbers of the first kind
$\left[{n\atop k}\right]$ and their type-$B$ analogues, denoted by
$B(n,k)$, are defined by

$$
t(t+1)\cdots(t+n-1)
=
\sum_{k=0}^{n}\left[{n\atop k}\right]t^k,
\qquad
(t+1)(t+3)\cdots(t+2n-1)
=
\sum_{k=0}^{n}B(n,k)t^k.
$$
These notations and the corresponding forms of the absorption
probabilities are used in
\cite[Section~2, Theorems~2.1 and~2.3]{KVZ2017weyl}.
In particular, the formula for a single walk takes the form

$$
\Pp\left(0\in\conv(S_1,\dots,S_n)\right)
=
\frac{2}{2^n n!}
\sum_{i\ge0}B(n,d+1+2i).
$$

Moreover,

$$
(t+1)(t+2)\cdots(t+n)
=
\sum_{k=0}^{n}
\left[{n+1\atop k+1}\right]t^k,
$$
and the formula for a single bridge can be written as

$$
\Pp\left(0\in\conv(R_1,\dots,R_n)\right)
=
\frac{2}{(n+1)!}
\sum_{i\ge0}
\left[{n+1\atop d+2+2i}\right].
$$
The formulas for a bridge and a walk are presented in precisely this
form in~\cite[Theorems~2.1 and~2.3]{KVZ2017weyl}.
\end{remark}

\subsection{The Arcsine Law and Its Multidimensional Analogue}

\paragraph{The one-dimensional case.}

Let $X_1,\dots,X_n\in\R$ be one-dimensional symmetrically exchangeable
random variables, and put
$S_k=X_1+\cdots+X_k$. Suppose that
$\Pp(S_k=0)=0$ for every $k\in[n]$. Denote the number of positive
partial sums by

$$
N_n^+:=\#\{k\in[n]:S_k>0\}.
$$
The classical Sparre Andersen law
\cite{SparreAndersenI,SparreAndersenII} states that
\begin{equation}
\label{eq:sparre-andersen}
\Pp(N_n^+=q)
=
\frac{1}{4^n}
\binom{2q}{q}
\binom{2n-2q}{n-q},
\qquad 0\le q\le n.
\end{equation}

This formula can be directly related to conic partitions. Every nonzero
linear functional on $\R$ has the form $x\mapsto cx$, where $c\neq0$.
Consequently, a partition is linear if and only if one of its parts
consists of the positive partial sums and the other consists of the
negative ones. Thus, up to interchanging its parts, there is a unique
linear partition:

$$
\{i:S_i>0\}\sqcup\{i:S_i<0\}.
$$
By Statement~\ref{stat:cone-linear-separation}, all other partitions are
conic. Since the two parts of a partition are distinguished in the
definition of $Z_q$, for every realization we have
\begin{equation}
\label{eq:Zq-one-dimensional}
Z_q(S)
=
\binom nq
-
\mathbf 1_{\{N_n^+=q\}}
-
\mathbf 1_{\{N_n^+=n-q\}}.
\end{equation}

The symmetry in distribution
$N_n^+\overset d=n-N_n^+$ and
\eqref{eq:sparre-andersen} imply that

$$
\E Z_q(S)
=
\binom nq
-
\frac{2}{4^n}
\binom{2q}{q}
\binom{2n-2q}{n-q}.
$$
That is,

$$
\Pp(N_n^+=q)
=
\frac12\left(\binom nq-\E Z_q(S)\right).
$$
Thus, in the one-dimensional case, the numbers
$\E Z_q(S)$ uniquely determine the distribution of the number of
positive partial sums. In arbitrary dimension, the difference
$\binom nq-\E Z_q(S)$ is the expected number of linear partitions whose
first part has cardinality $q$. In this sense, the main theorem gives a
multidimensional generalization of the Sparre Andersen distribution
itself.

\paragraph{The Kabluchko--Vysotsky--Zaporozhets multidimensional analogue.}

Kabluchko, Vysotsky and Zaporozhets proposed another multidimensional
analogue of the Sparre Andersen law, based on the binomial moments of the
number of positive partial sums; see
\cite[Theorem~1.2]{KVZ2019arcsine}.

For $1\le k\le n$, put

$$
M_{n,k}^{(d)}
:=
\#\left\{
1\le i_1<\cdots<i_k\le n:
0\notin\conv(S_{i_1},\dots,S_{i_k})
\right\}.
$$
Let

$$
(t+1)(t+3)\cdots(t+2k-1)
=
\sum_{j=0}^{k}a_j^{(k)}t^j.
$$
If the joint distribution of the increments is invariant under the
group $B_n$, and if the points $S_1,\dots,S_n$ are almost surely in
general linear position, then
\begin{equation}
\label{eq:multidimensional-arcsine}
\E M_{n,k}^{(d)}
=
\binom nk
\frac{2}{2^k k!}
\sum_{i\ge0}a_{d-1-2i}^{(k)},
\qquad 1\le k\le n,
\end{equation}
where $a_j^{(k)}:=0$ for $j<0$ or $j>k$.

Kabluchko, Vysotsky and Zaporozhets derive
\eqref{eq:multidimensional-arcsine} from the absorption formula by
regrouping the increments into random consecutive blocks; see
\cite[Section~3.1]{KVZ2019arcsine}. Since the absorption formula above
was obtained as a consequence of the main theorem, their argument also
recovers \eqref{eq:multidimensional-arcsine}.

\section*{Declaration on the Use of Generative AI}

During the preparation of this manuscript, the author used GPT-5.6 Sol
as an assistive tool for mathematical exploration, drafting, and
language editing. In particular, the tool assisted in adapting the cited
enumerative results on Smirnov words and cyclic Smirnov words to the
present setting, leading to the closed-form generating functions in
Section~7 and the explicit generating function for Radon partitions.
The underlying combinatorial results are credited to the original
sources cited in the manuscript. All AI-assisted derivations, formulas,
arguments, and text were independently checked, revised, and approved
by the author. The author takes full responsibility for the accuracy,
originality, citations, and content of the manuscript.

\renewcommand{\refname}{References}


\begin{thebibliography}{99}

\bibitem{KVZ2019arcsine}
Z.~Kabluchko, V.~Vysotsky, D.~Zaporozhets,
\emph{A multidimensional analogue of the arcsine law for the number
of positive terms in a random walk},
Bernoulli \textbf{25} (2019), no.~1, 521--548;
\href{https://arxiv.org/abs/1610.02861}{arXiv:1610.02861}.

\bibitem{Barysheva}
K.~Barysheva,
\emph{The Sylvester--Radon problem for random walks
and linear images of Gaussian samples},
preprint, 2026.

\bibitem{KVZ2017weyl}
Z.~Kabluchko, V.~Vysotsky, D.~Zaporozhets,
\emph{Convex hulls of random walks, hyperplane arrangements,
and Weyl chambers},
Geom. Funct. Anal. \textbf{27} (2017), no.~4, 880--918;
\href{https://arxiv.org/abs/1510.04073}{arXiv:1510.04073}.

\bibitem{KVZ2017faces}
Z.~Kabluchko, V.~Vysotsky, D.~Zaporozhets,
\emph{Convex hulls of random walks: expected number of faces
and face probabilities},
Adv. Math. \textbf{320} (2017), 595--629;
\href{https://arxiv.org/abs/1612.00249}{arXiv:1612.00249}.

\bibitem{Stanley}
R.~P.~Stanley,
\emph{An introduction to hyperplane arrangements},
in: \emph{Geometric Combinatorics},
IAS/Park City Mathematics Series, vol.~13,
American Mathematical Society, Providence, RI, 2007,
pp.~389--496.

\bibitem{Zaslavsky}
T.~Zaslavsky,
\emph{Facing up to arrangements: face-count formulas
for partitions of space by hyperplanes},
Mem. Amer. Math. Soc., no.~154, 1975.

\bibitem{SparreAndersenI}
E.~Sparre Andersen,
\emph{On the fluctuations of sums of random variables},
Math. Scand. \textbf{1} (1953), 263--285.

\bibitem{SparreAndersenII}
E.~Sparre Andersen,
\emph{On the fluctuations of sums of random variables II},
Math. Scand. \textbf{2} (1954), 195--223.

\bibitem{Radon1921}
J.~Radon,
\emph{Mengen konvexer Körper, die einen gemeinsamen Punkt enthalten},
Math. Ann. \textbf{83} (1921), 113--115.

\bibitem{Matousek}
J.~Matoušek,
\emph{Lectures on Discrete Geometry},
Graduate Texts in Mathematics, vol.~212,
Springer, New York, 2002.

\bibitem{EllzeyWachs}
B.~Ellzey and M.~L.~Wachs,
\emph{Enumerators of Smirnov words by descents and cyclic descents},
arXiv:1901.01591, 2019.

\bibitem{KabluchkoPanzo}
Z.~Kabluchko and H.~Panzo,
\emph{A refinement of the Sylvester problem: probabilities of
combinatorial types},
Discrete Comput. Geom. (2026);
\href{https://arxiv.org/abs/2501.16166}{arXiv:2501.16166}.

\bibitem{GodlandKabluchko}
T.~Godland and Z.~Kabluchko,
\emph{Positive hulls of random walks and bridges},
Stochastic Process. Appl. \textbf{147} (2022), 327--362;
\href{https://arxiv.org/abs/2104.05542}{arXiv:2104.05542}.

\bibitem{Ziegler}
G.~M.~Ziegler,
\emph{Lectures on Polytopes},
Graduate Texts in Mathematics, vol.~152,
Springer, New York, 1995.

\bibitem{KlivansSwartz}
C.~J.~Klivans and E.~Swartz,
\emph{Projection volumes of hyperplane arrangements},
Discrete Comput. Geom. \textbf{46} (2011), 417--426;
\href{https://arxiv.org/abs/1001.5095}{arXiv:1001.5095}.

\bibitem{ShareshianWachs}
J.~Shareshian and M.~L.~Wachs,
\emph{Eulerian quasisymmetric functions},
Adv. Math. \textbf{225} (2010), no.~6, 2921--2966;
\href{https://arxiv.org/abs/0812.0764}{arXiv:0812.0764}.

\bibitem{CarlitzScovilleVaughan}
L.~Carlitz, R.~Scoville and T.~Vaughan,
\emph{Enumeration of pairs of sequences by rises, falls and levels},
Manuscripta Math. \textbf{19} (1976), 211--243.

\bibitem{BenderKnuth}
E.~A.~Bender and D.~E.~Knuth,
\emph{Enumeration of plane partitions},
J. Combin. Theory Ser. A \textbf{13} (1972), 40--54.

\bibitem{Wendel}
J.~G.~Wendel,
\emph{A problem in geometric probability},
Math. Scand. \textbf{11} (1962), 109--111.
\end{thebibliography}
\end{document}